\documentclass[11pt,a4paper]{article}
\usepackage[a4paper,top=2cm,bottom=2cm,left=2cm,right=2cm,marginparwidth=1.75cm]{geometry}
\usepackage[english]{babel}
\usepackage[utf8]{inputenc}
\usepackage[T1]{fontenc}

\usepackage{amsfonts, amsthm, amssymb, amsmath}
\usepackage{bbm}
\usepackage{mathrsfs}        %
\usepackage{dsfont}
\usepackage{mathtools}

\usepackage[svgnames]{xcolor}
\usepackage{graphicx}
\usepackage{caption}
\usepackage{float}
\usepackage{url}
\usepackage{enumitem}
\usepackage[colorlinks=true, allcolors=blue, unicode]{hyperref}

\numberwithin{equation}{section}

\definecolor{light-gray}{gray}{0.97}
\definecolor{Blue}{rgb}{0,0,0.5}
\definecolor{Green}{rgb}{0,0.75,0.0}
\definecolor{LightGray}{rgb}{0.6,0.6,0.6}
\definecolor{DarkGray}{rgb}{0.3,0.3,0.3}

\newtheorem{theorem}{Theorem}[section]
\newtheorem{lemma}[theorem]{Lemma}

\newtheorem{proposition}[theorem]{Proposition}

\theoremstyle{definition}

\newtheorem{definition}[theorem]{Definition}
\theoremstyle{remark}
\newtheorem{remark}[theorem]{Remark}

\def\paragraph#1{\noindent \textbf{#1}}

\newcommand{\defeq}{\mathrel{\mathop:}=}
\newcommand{\eqdef}{=\mathrel{\mathop:}}

\newcommand{\E}{{\mathbb{E}}}
\newcommand{\N}{{\mathbb{N}}}
\newcommand{\R}{{\mathbb{R}}}
\def\P{\mathbb{P}}

\def \cC {{\cal C}}
\def \cF {{\cal F}}
\def \cG {{\cal G}}
\def \cN {{\cal N}}

\def\I{\mathscr{I}}

\DeclareMathOperator{\Ber}{Bernoulli}
\DeclareMathOperator{\diag}{diag}
\DeclareMathOperator{\tr}{tr}
\DeclareMathOperator{\vek}{vec}
\def\Var{\mathop{\rm Var}\nolimits}
\def\Cov{\mathop{\rm Cov}\nolimits}
\def\toP{\xrightarrow{\P}}

\usepackage[
backend=biber,
style=alphabetic,
giveninits=true,
sortlocale=auto,
date=year,
natbib=true,
url=false,
doi=true,
isbn=false,
eprint=false,
maxnames=999,
maxbibnames=999,
maxcitenames=50
]{biblatex}
\appto{\bibsetup}{\sloppy}
\renewbibmacro{in:}{\ifentrytype{article}{}{\printtext{\bibstring{in}\intitlepunct}}}
\makeatletter
\def\@fnsymbol#1{\ifcase#1\or a\or b\or c\or d\fi}
\makeatother

\newenvironment{namedtheorem}[1][]{%
	\phantomsection\label{thm:named#1}%
	\begin{trivlist}\item[\hskip\labelsep\bfseries Theorem #1.]\itshape}{%
	\end{trivlist}}
\newcommand{\namedthmref}[1]{\hyperref[thm:named#1]{Theorem~#1}}

\newcommand{\IPR}{\mathrm{IPR}}
\newcommand{\vol}{\mathrm{vol}}
\newcommand{\Stail}{S_{\mathrm{tail}}}

\title{A central limit theorem for expected meeting times\\on Erd\H{o}s--R\'enyi graphs}
\author{Thomas\,M. van Belle\thanks{Work carried out at the Fakult\"at f\"ur
Mathematik, Universit\"at Duisburg-Essen, Thea-Leymann-Str.~9, 45127 Essen,
Germany.} \and Anton
Klimovsky\thanks{Julius-Maximilians-Universit\"at W\"urzburg, Institut f\"ur
Mathematik, Lehrstuhl f\"ur Mathematik VIII: Angewandte Stochastik,
Emil-Fischer-Str.~30, 97074 W\"urzburg, Germany.
\texttt{anton.klimovsky@mathematik.uni-wuerzburg.de}}}
\date{}

\begin{document}
\hypersetup{
  pdftitle={A central limit theorem for expected meeting times on Erd\H{o}s--R\'enyi graphs},
  pdfauthor={Thomas M. van Belle, Anton Klimovsky},
  pdfsubject={Probability Theory}
}
\maketitle

\begin{abstract}
	We study the fluctuations, with respect to the random graph, of the expected meeting
time $t^\pi_{\mathrm{meet}}$ of two independent simple random walks started from
stationarity on the Erd\H{o}s--R\'enyi graph $G(n,p_n)$. The expectation is over the
walks, with the graph fixed. Let $\mu=np_n$. We prove a central limit theorem for
$t^\pi_{\mathrm{meet}}$ on the scale $\sigma_n=\sqrt{2n}\,(1-p_n)/\mu$ throughout the
regime $\mu\gg\log n$, $\limsup p_n<1$. In particular $t^\pi_{\mathrm{meet}}=n(1+o(1))$
with high probability. The proof writes $t^\pi_{\mathrm{meet}}$ exactly through the
resolvent of the product chain killed on the diagonal. Removing the stationary rank-one
mode by the Sherman--Morrison formula leaves the inverse participation ratio
$\IPR=\Vert\pi\Vert_2^{-2}$ as the leading term. The $\IPR$ satisfies the same central
limit theorem. Its linearisation has an exact variance formula, and its dominant
component is a degenerate quadratic form indexed by the triangular graph. The
difference $t^\pi_{\mathrm{meet}}-\IPR$ has mean of order $n/\mu$, which exceeds
$\sigma_n$, but fluctuations are $o(\sigma_n)$.


\end{abstract}

\section{Introduction}\label{sec:introduction}
Let $G$ be a finite connected graph and let $(X_t)_{t\geq0}$, $(Y_t)_{t\geq0}$ be two
independent discrete-time simple random walks on $G$, each started from the stationary distribution
$\pi$. Their meeting time is
\begin{equation}
	\tau_{\mathrm{meet}} \defeq \inf\{t\geq 0 : X_t = Y_t\},
	\qquad
	t^\pi_{\mathrm{meet}} \defeq \E\left[\tau_{\mathrm{meet}}\right],
\end{equation}
the expectation being over the two walks with the graph held fixed. Meeting times
control the voter model, through its duality with coalescing random
walks~\cite{liggett1985interacting, cox1989coalescing, oliveira_mean_2013}, and more
generally consensus dynamics on networks~\cite{chen_convergence_2016}.

On many graph sequences, $t^\pi_{\mathrm{meet}}$ is governed by a single scalar, the
\emph{inverse participation ratio}
\begin{equation}\label{eq:iprdef}
	\IPR \defeq \frac{1}{\Vert\pi\Vert_2^2} = \left(\sum_{x\in V}\pi(x)^2\right)^{-1}.
\end{equation}
The prediction that $t^\pi_{\mathrm{meet}}$ is $\IPR$ times a constant determined by the
local geometry goes back to Durrett~\cite{durrett_features_2010}. On the directed
configuration model it is a theorem of Avena, Capannoli, Hazra and
Quattropani~\cite{avena_meeting_2023}. On the Erd\H{o}s--R\'enyi graph $G(n,p_n)$ the
companion paper~\cite{vanbelle2024meeting} proves
\begin{equation}\label{eq:lln}
	t^\pi_{\mathrm{meet}} = \frac{1}{\Vert\pi\Vert_2^2}\left(1+o(1)\right) = n\left(1+o(1)\right)
\end{equation}
with high probability for mean degree at least $(\log n)^{1+\delta}$. As a statement
about the random graph, \eqref{eq:lln} is a law of large numbers. The central limit
theorem below covers the full regime $\mu\gg\log n$ and in particular gives the law of
large numbers there.

\subsection{Results}
Throughout, $\mu \defeq np_n$\footnote{The companion paper~\cite{vanbelle2024meeting} writes $d = (n-1)p_n$ for the mean degree of $G(n,p_n)$. The two conventions differ by $p_n\leq 1$, which does not affect the asymptotic statements.} and
\begin{equation}\label{eq:sigmandef}
	\sigma_n \defeq \frac{\sqrt{2n}\,(1-p_n)}{\mu}.
\end{equation}
We work in the regime $\mu\gg\log n$, above the connectivity threshold.\footnote{This is the standard
hypothesis in this line of work. It is stronger than connectivity with high
probability, which holds at $\mu=\log n+\omega(1)$. It is used only through the degree
and spectral control of Lemma~\ref{lem:goodevent}.}

\begin{namedtheorem}[A]
	Let $p_n$ satisfy $\mu = np_n \gg \log n$ and $\limsup_{n\to\infty}p_n < 1$. Then,
	the expected meeting time from stationarity\footnote{On graphs that are disconnected
	or bipartite two walks need not meet, and we set $t^\pi_{\mathrm{meet}}\defeq0$ there
	(Section~\ref{sec:preliminaries}). These graphs have probability $O(n^{-k})$ for every
	fixed $k$ (Lemma~\ref{lem:goodevent}).} satisfies
	\begin{equation}
		\frac{t^\pi_{\mathrm{meet}} - \E\left(t^\pi_{\mathrm{meet}}\right)}{\sigma_n}
		\xrightarrow[n\to\infty]{d} \cN(0,1),
	\end{equation}
	equivalently
	\begin{equation}
		\frac{\mu\sqrt n}{\sqrt2\,(1-p_n)}
		\left(\frac{t^\pi_{\mathrm{meet}}}{n} - \E\left(\frac{t^\pi_{\mathrm{meet}}}{n}\right)\right)
		\xrightarrow[n\to\infty]{d} \cN(0,1).
	\end{equation}
\end{namedtheorem}

The condition $\limsup p_n<1$ keeps
$1-p_n$ bounded away from zero. As $p_n\to1$, $\sigma_n$ vanishes, because the complete
graph has a deterministic stationary distribution. We subtract the mean $\E(t^\pi_{\mathrm{meet}})$; see the paragraph on the remainder below. The proof
rests on the corresponding statement for the inverse participation ratio.

\begin{namedtheorem}[B]
	Let $p_n$ satisfy $\mu = np_n \gg \log n$ and $\limsup_{n\to\infty}p_n < 1$. Then,
	\begin{equation}
		\frac{\IPR - \E\left(\IPR\right)}{\sigma_n} \xrightarrow[n\to\infty]{d} \cN(0,1).
	\end{equation}
	Moreover, with $\beta \defeq 1+(n-2)p_n$,
	\begin{equation}
		\E\left(\IPR\right) = \frac{n(n-1)p_n}{\beta} + O\left(\mu^{-1}\right)
		= n + 1 - \frac{n}{\mu} + O\left(\frac{n}{\mu^2}\right),
	\end{equation}
	and the linearisation $Q_{\IPR}$ of $\IPR$, defined in~\eqref{eq:Qdef}, has variance $\sigma_n^2\left(1+O(\mu^{-1})\right)$,
	given in closed form by~\eqref{eq:varQclosed}.
\end{namedtheorem}

The quantity $\IPR=S_1^2/S_2$ is a
rational function of the first two degree sums. Its linearisation has the exact Hoeffding
decomposition $Q_{\IPR}=2(L-T_2)/\beta^2$ (Lemma~\ref{lem:hoeffdingQ}), where $L$ is the
centred number of edges and $T_2$ is a clean, or completely degenerate, quadratic form
in the centred edge indicators, indexed by the triangular graph.
Clean means that the conditional expectation of $T_2$ given any single edge
indicator vanishes. This gives the variance in closed form for every $n$ and $p$
(Lemma~\ref{lem:varianceQ}). The first-order part carries a vanishing share of the
variance, and the limit law of $T_2$ follows from the central limit theorem of de
Jong~\cite{dejong1987clt, dejong1990clt}. The closed form exhibits the factor $(1-p_n)^2$
in $\sigma_n$, which matters when $p_n$ is bounded away from zero
(Remark~\ref{rem:onemunusp}). The mean, by contrast, depends on $p_n$ only through $\mu$
up to an error $O(n/\mu^3+1/\mu)$ (Remark~\ref{rem:onemunusptwo}).

\subsection{Organisation}
Section~\ref{sec:relatedwork} discusses related work. Section~\ref{sec:preliminaries}
fixes notation and collects the degree and spectral estimates. Section~\ref{sec:ipr} proves
\namedthmref{B}. Section~\ref{sec:resolvent} proves the resolvent identity for
$t^\pi_{\mathrm{meet}}$ and its expansion.
Section~\ref{sec:transfer} controls the remainder and proves \namedthmref{A}.
Section~\ref{sec:discussion} contains a discussion. Routine proofs are in
Appendix~\ref{sec:appendixproofs}.

\subsection{Main ideas of the proof}

The proof rests on three observations. First, killing the product chain on
both sides of the diagonal gives an exact resolvent identity for
$t^\pi_{\mathrm{meet}}$, with an operator that is symmetric for reversible chains
(Proposition~\ref{prop:quadraticform}). Second, the first-order fluctuations of the
number of edges and of the number of $2$-stars cancel in the ratio $S_1^2/S_2$ up to a
negligible part. The limit law therefore does not come from the first Hoeffding
projection. It comes from the degenerate quadratic form $T_2$ indexed by adjacent pairs
of edges, that is, by the edges of the triangular graph, and its variance is exact for
every $n$. Third, we do not bound the resolvent remainder itself. We bound its
fluctuation from graph to graph through the influence of a single edge. This gives
the full regime $\mu\gg\log n$. For $\log n\ll\mu\ll n^{1/4}$ the available
bound on the size of the remainder exceeds $\sigma_n$ and does not suffice.

Let $E$ be the orthogonal projection of $\ell^2(V\times V)$ onto functions supported
off the diagonal. Let
$\hat P \defeq \diag(\pi)^{1/2}P\diag(\pi)^{-1/2}$, and set
\begin{equation}
	u \defeq E\left(\sqrt\pi\otimes\sqrt\pi\right),
	\qquad
	\widetilde Q \defeq E\left(\hat P\otimes\hat P\right)E.
\end{equation}
For every chain with a strictly positive stationary distribution for which two
independent copies meet almost surely (in particular,
every irreducible aperiodic chain), Proposition~\ref{prop:quadraticform} gives the identity
\begin{equation}\label{eq:introresolvent}
	t^\pi_{\mathrm{meet}} = u^t\left(I - \widetilde Q\right)^{-1}u.
\end{equation}
The projection $E$ acts on both sides. So $\widetilde Q$ is symmetric when the chain is
reversible, unlike the one-sided operator of~\cite{vanbelle2024meeting}
(Remark~\ref{rem:twosided}). This symmetry is what makes the expansion below exact.

The top singular value of $\hat P\otimes\hat P$ is $1$, with left and right singular
vector $\sqrt\pi\otimes\sqrt\pi$, and every other singular value is at most
$\lambda_\star=\sigma_2(\hat P)$. The application is reversible and could be phrased
with eigenvalues. We use singular values because the identity and the rank-one removal
hold without reversibility (Remark~\ref{rem:nonreversible}). Removing the rank-one term $uu^t$ leaves an
operator of norm at most $\lambda_\star$. For the reversible walk the singular values of
$\hat P$ are the absolute values of its eigenvalues. Splitting $\widetilde Q = uu^t + K$ and applying the
Sherman--Morrison formula gives
\begin{equation}\label{eq:introsm}
	t^\pi_{\mathrm{meet}} = \frac{u^tR_Ku}{1-u^tR_Ku},
	\qquad R_K \defeq (I-K)^{-1},
\end{equation}
whenever $\Vert K\Vert<1$, and Lemma~\ref{lem:uRKu} gives
\begin{equation}\label{eq:introexpansion}
	u^tR_Ku = 1 - \Vert\pi\Vert_2^2 + \frac{1}{\vol(G)} - \Vert\pi\Vert_2^4 + \delta,
	\qquad \delta \defeq u^tKR_KKu \geq 0.
\end{equation}
Inverting, $t^\pi_{\mathrm{meet}}=\IPR-2+R_n$, where $R_n$ consists of explicit degree
functionals and the term $\delta/\Vert\pi\Vert_2^4$. \namedthmref{A} follows from
\namedthmref{B} once $R_n-\E(R_n)=o_\P(\sigma_n)$.

The remainder is not small. Its mean is of order $n/\mu$, which exceeds $\sigma_n$ for
every $\mu\ll n$. So \namedthmref{A} subtracts the mean of $t^\pi_{\mathrm{meet}}$, and we
show that the remainder minus its mean is negligible. The hardest part is the tail
$\Stail=\sum_{k\geq3}u^tK^ku$ of $\delta$. Its fluctuation is controlled in Theorem~\ref{thm:tailconcentration}. Table~\ref{tab:scales} in
Section~\ref{sec:transfer} lists all contributions and their scales.

\section{Related work}\label{sec:relatedwork}
\paragraph{Meeting times and the participation ratio.}
Durrett~\cite{durrett_features_2010} predicted that the meeting time of two random walks
on a well-mixing graph is $\Vert\pi\Vert_2^{-2}$ times a constant determined by the
local geometry. The same scalar governs the mean-field analysis of the voter model and
of coalescing random walks; see Aldous~\cite{aldous_interacting_2013} and Oliveira's
mean-field condition~\cite{oliveira_mean_2013}. Avena, Capannoli, Hazra and
Quattropani~\cite{avena_meeting_2023} prove an exponential limit law for the meeting
time on the directed configuration model, with first order linear in $n$ and a constant
read off from the degree sequence. Their proof uses a first visit time lemma under fast
mixing and anti-concentration of $\pi$. Koval, Peres and Trapman~\cite{koval2026meeting}
obtain the order $n$ for meeting, coalescence and consensus times on the giant component
of $G(n,p_n)$ down to the critical window. Further results on random graphs and in
mean-field settings are in~\cite{cooper_multiple_2010, kanade_coalescence_2023,
hermon_mean_2022, quattropani_mixing_2023, avena_discordant_2024}. These give laws of large numbers for meeting, coalescence or consensus times, or
related mixing estimates. \namedthmref{A} describes the Gaussian fluctuations of the meeting time
around them.

\paragraph{Fluctuations of hitting times.}
L\"owe and Terveer~\cite{lowe_central_2023, lowe2025central} prove central limit
theorems for averaged hitting times of the simple random walk on $G(n,p_n)$. Their
fluctuations are of order $\sqrt n$. The fluctuations in \namedthmref{A} are smaller
by the factor $\sqrt2(1-p_n)/\mu$. They come from the second-order part $T_2$ of the
degree statistics. For fixed $p$, Ottolini and
Steinerberger~\cite{ottolini2023concentration} show that individual hitting times are
close to explicit functions of the number of edges, the degree of the target and the
distance.

\paragraph{The singular value viewpoint.}
This paper continues the companion papers~\cite{vanbelle2024meeting,
vanbelle2026hitting}. For a chain that is not reversible, the singular value
decomposition of the generator replaces the eigendecomposition. Singular values are
real and singular subspaces are orthogonal for every chain. In~\cite{vanbelle2024meeting}
this gives an exact spectral formula for the expected meeting time and the law of large
numbers~\eqref{eq:lln}. In~\cite{vanbelle2026hitting} it gives hitting time asymptotics
for the directed Erd\H{o}s--R\'enyi graph. Proposition~\ref{prop:quadraticform} gives a
second formula for the expected meeting time, and the mode it removes is again a singular
mode; see Remark~\ref{rem:nonreversible}.

\paragraph{Spectral estimates for $G(n,p_n)$.}
The only spectral estimate we use is $\lambda_\star(\hat P)=O(\mu^{-1/2})$ with high
probability in the connected regime. It goes back to Feige and Ofek~\cite{feige2005spectral} and to
Oliveira~\cite{oliveira2009concentration, oliveira2010sums}; see also Chung, Lu and
Vu~\cite{chung2003spectra} and Tropp's survey~\cite{tropp2012user}. We use no
eigenvector information about $\hat P$, in particular no sup-norm bound of the type
in~\cite{alt_extremal_2021, he2019local, abbe_entrywise_2020}; see
Remark~\ref{rem:nodeloc}.

\paragraph{Subgraph counts and $U$-statistics.}
Central limit theorems for subgraph counts in $G(n,p)$ are classical; see Janson and
Nowicki~\cite{janson1991asymptotic}. For $\IPR$ the first-order projections of the
number of edges and the number of $2$-stars cancel to leading order in the linearisation, so the limit law
is not a consequence of a joint central limit theorem for the two counts
(Remark~\ref{rem:degenerate}). After its negligible first-order component is removed,
the linearisation of Lemma~\ref{lem:hoeffdingQ} is a clean quadratic form, and the limit
law follows from de Jong's theorem~\cite{dejong1987clt, dejong1990clt}. What \namedthmref{B} adds is the exact
variance and the factor $(1-p_n)^2$ for every $p_n$ with
$\limsup p_n<1$. For concentration inequalities we follow Boucheron, Lugosi and
Massart~\cite{boucheron2013concentration}.

\section{Preliminaries}\label{sec:preliminaries}
\subsection{Graphs, walks and conventions}
Let $G=(V,E(G))$ be a finite connected simple graph on $V=[n]$ with adjacency matrix $A$,
degrees $d_x=\sum_yA_{xy}$, degree matrix $D=\diag(d_1,\dots,d_n)$ and volume
\begin{equation}
	\vol(G) \defeq \sum_{x\in V} d_x = 2|E(G)|.
\end{equation}
The simple random walk has transition matrix $P=D^{-1}A$ and reversible stationary
distribution $\pi_x = d_x/\vol(G)$. We write $\Pi\defeq\diag(\pi)$ and
\begin{equation}\label{eq:hatPdef}
	\hat P \defeq \Pi^{1/2}P\,\Pi^{-1/2} = D^{-1/2}AD^{-1/2},
\end{equation}
the \emph{symmetrised} transition matrix. Its eigenvalues are written
$1=\lambda_1\geq\lambda_2\geq\dots\geq\lambda_n\geq-1$, with $\lambda_1$ attained at
$v_1=\sqrt\pi\defeq(\sqrt{\pi_x})_{x\in V}$, and we set
\begin{equation}\label{eq:lambdastar}
	\lambda_\star \defeq \max_{2\leq j\leq n}\left|\lambda_j\right|
	= \sigma_2\left(\hat P\right).
\end{equation}
For a symmetric $\hat P$ the second eigenvalue in modulus and the second singular value
coincide; we use the two descriptions interchangeably and note where the distinction
would matter, in Remark~\ref{rem:nonreversible}.

All norms are the unweighted Euclidean norms on $\ell^2(V)$ and $\ell^2(V\times V)$.
The stationary weight is carried by the conjugation~\eqref{eq:hatPdef} and not by the
inner product.

Let $E$ denote the diagonal killing operator on $\ell^2(V\times V)$,
\begin{equation}\label{eq:Edef}
	\left(Ev\right)(x,y) = \I\{x\neq y\}\,v(x,y),
\end{equation}
an orthogonal projection, and write $I-E$ for the complementary projection onto the
diagonal. We freely identify $\ell^2(V\times V)$ with the space of $n\times n$ matrices
through $v=\vek(M)$, under which $(\hat P\otimes\hat P)\vek(M)=\vek(\hat PM\hat P)$ and
$E$ zeroes the diagonal of $M$. For a matrix $M$ we write $M^\circ$ for $M$ with its
diagonal set to zero, and $\Vert M\Vert_F$ for the Frobenius norm, so that
$\Vert\vek(M)\Vert=\Vert M\Vert_F$. Finally we set
\begin{equation}\label{eq:udef}
	\phi \defeq \sqrt\pi\otimes\sqrt\pi, \qquad u \defeq E\phi,
	\qquad c \defeq \Vert\pi\Vert_2^2 = \frac{1}{\IPR},
\end{equation}
so that, as matrices, $\phi$ corresponds to $\sqrt\pi\sqrt\pi^{\,t}$ and $u$ to
$\sqrt\pi\sqrt\pi^{\,t}-\Pi$; in particular
\begin{equation}\label{eq:unorm}
	\Vert u\Vert^2 = 1 - c.
\end{equation}

\subsection{The random graph, and the two degree statistics}
\begin{definition}[Erd\H{o}s--R\'enyi random graph]\label{def:ER}
	For $n\in\N$ and $p_n\in(0,1)$, $G(n,p_n)$ is the random graph on $V=[n]$ in which
	each of the $\binom n2$ unordered pairs is present independently with probability
	$p_n$. We write
	\begin{equation}
		\mu \defeq np_n
	\end{equation}
	for the expected degree scale, so that $\E(d_x)=(n-1)p_n=\mu-p_n$ and
	$\Var(d_x)=(n-1)p_n(1-p_n)$.
\end{definition}

We normalise by $\mu$ rather than by $(n-1)p_n$. The two differ by a factor
$1+O(\mu^{-1})$, and where a constant depends on the choice we give the exact
expression.

All degree-dependent terms needed below can be expressed through two statistics. Following the classical
description of $\IPR$ as a ratio of graph counts, put
\begin{equation}\label{eq:S1Tdef}
	S_1 \defeq \sum_{x\in V}d_x = 2|E(G)|,
	\qquad
	T \defeq \sum_{x\in V}\sum_{\substack{y<z\\ y,z\neq x}} A_{xy}A_{xz},
\end{equation}
the volume and the number of $2$-stars, and
\begin{equation}\label{eq:S2def}
	S_2 \defeq \sum_{x\in V}d_x^2 = S_1 + 2T,
\end{equation}
the last identity because $\sum_xd_x^2=\sum_{x,y,z}A_{xy}A_{xz}$ splits into the
$y=z$ diagonal, contributing $S_1$, and the $2$-stars, contributing $2T$. Since
$\pi_x=d_x/S_1$,
\begin{equation}\label{eq:IPRasratio}
	\IPR = \frac{1}{\Vert\pi\Vert_2^2} = \frac{S_1^2}{S_2} = \frac{S_1^2}{S_1+2T},
	\qquad
	\Vert\pi\Vert_2^2 = \frac{S_2}{S_1^2}.
\end{equation}

\begin{lemma}[Moments of the degree statistics]\label{lem:degreemoments}
	On $G(n,p_n)$, with $p\defeq p_n$,
	\begin{align}
		\E\left(S_1\right) &= n(n-1)p,
		&
		\Var\left(S_1\right) &= 2n(n-1)p(1-p),
		\\
		\E\left(T\right) &= \frac{n(n-1)(n-2)}{2}p^2,
		&
		\Cov\left(S_1,T\right) &= 2n(n-1)(n-2)p^2(1-p),
	\end{align}
	and
	\begin{equation}
		\Var\left(T\right) = n\binom{n-1}{2}p^2\left(1-p^2\right)
		+ n(n-1)(n-2)(2n-5)p^3(1-p).
	\end{equation}
	All five identities are exact, with no error term.
\end{lemma}

The proof is in Appendix~\ref{sec:appendixproofs}.

\subsection{The good event}
\begin{definition}[Good event]\label{def:goodevent}
	For $\nu\in(0,\frac12)$ let
	\begin{equation}
		\cF_\nu \defeq \left\{\forall x\in V:\ \left|\frac{d_x}{\mu}-1\right|\leq\nu\right\},
		\qquad
		\cG_\nu \defeq \left\{\lambda_\star\left(\hat P\right)\leq\frac{C_\star}{\sqrt\mu}\right\},
	\end{equation}
	for a constant $C_\star>0$ to be chosen below, and set $\cC_n\defeq\cF_\nu\cap\cG_\nu$.
\end{definition}

\begin{lemma}[The good event has high probability]\label{lem:goodevent}
	Let $\mu\gg\log n$. Then for every fixed $\nu\in(0,\frac12)$ and every $k>0$ there is
	$C_\star=C_\star(\nu,k)$ with
	\begin{equation}
		\P\left(\cC_n^c\right) = O\left(n^{-k}\right).
	\end{equation}
	On $\cC_n$ one has $d_x\asymp\mu$ uniformly, and consequently
	\begin{equation}\label{eq:goodeventscales}
		\Vert\pi\Vert_2^2 \asymp \frac1n,
		\qquad
		\vol(G) \asymp n\mu,
		\qquad
		\sum_{x\in V}\pi_x^3 \asymp \frac1{n^2}.
	\end{equation}
\end{lemma}

The event $\cC_n$ depends on $k$ through $C_\star$. Whenever $\cC_n$ is used, $\nu$ is
fixed and $k$ is fixed large enough for the argument in question.

The proof is in Appendix~\ref{sec:appendixproofs}. The spectral part reduces to the
tail bound for $\Vert A-\E(A)\Vert$ of Bandeira and van
Handel~\cite[Corollary~3.12 and Remark~3.13]{bandeira2016sharp}, which gives
$\Vert A-\E(A)\Vert=O(\sqrt\mu)$. On $\cC_n$, for $n$ large, $\lambda_\star<1$; hence
$\hat P$ has a simple eigenvalue $1$ and no eigenvalue $-1$, so $G$ is connected and
non-bipartite. In particular, two independent copies of the walk meet almost surely and
the identities of Section~\ref{sec:resolvent} apply.

To make every quantity defined on all graphs, we set $\IPR\defeq n$ on the graph with
no edges. On graphs that are disconnected or bipartite we set
$t^\pi_{\mathrm{meet}}\defeq0$, together with every quantity derived from the walk. On
a connected bipartite graph two walks started on opposite sides never meet, so
$t^\pi_{\mathrm{meet}}$ would be infinite. All these graphs lie in $\cC_n^c$.

\begin{lemma}[Deterministic polynomial bounds]\label{lem:polybounds}
	Every graph on $n\geq2$ vertices satisfies $1\leq\IPR\leq n$. Every graph with at
	least one edge satisfies $0\leq S_1^3/S_2^2\leq n^2$. Every connected non-bipartite
	graph satisfies $t^\pi_{\mathrm{meet}}\leq n^6$.
\end{lemma}

\begin{proof}
	The bounds on $\IPR$ follow from $\sum_x\pi_x=1$ and the Cauchy--Schwarz inequality.
	Since $d_x^2\geq d_x$ for integers, $S_2\geq S_1>0$, so $S_1^3/S_2^2\leq S_1\leq n^2$.
	For the meeting time, consider the tensor product $G\times G$. Its vertex set is
	$V\times V$, and $(x,y)\sim(x',y')$ if $x\sim x'$ and $y\sim y'$, so that $(x,y)$
	has degree $d_xd_y$. The pair $(X_t,Y_t)$ moves from $(x,y)$ to $(x',y')$ with
	probability $1/(d_xd_y)$ whenever $x\sim x'$ and $y\sim y'$. This is the transition
	probability of the simple random walk on $G\times G$. If $G$ is connected
	and not bipartite, then $P^t(x,x')>0$ for all $x,x'$ and all large $t$, so $G\times G$
	is connected. It has $n^2$ vertices and $\vol(G)^2/2\leq n^4/2$ edges. On a
	connected graph with $m$ edges and $N$ vertices the expected hitting time of any
	vertex from any vertex is at most $2m(N-1)$~\cite{lovasz_random_1996}. The meeting
	time is the hitting time of the diagonal. Its expectation from any starting pair is
	at most the expected hitting time of a single vertex of the diagonal. So
	$t^\pi_{\mathrm{meet}}\leq n^4\cdot n^2$.
\end{proof}

The globally defined quantities used in the proof of \namedthmref{A} are bounded by
fixed powers of $n$ on every graph, by this lemma or by the
truncations~\eqref{eq:Stailconvention} and~\eqref{eq:deltatilde}. The required bounds
are collected in that proof. For such quantities the bad event is negligible in the
following sense.
Let $X$ satisfy $|X|\leq n^K$ on every graph, for a fixed $K$. By
Lemma~\ref{lem:goodevent}, for every $k$,
\begin{equation}\label{eq:badeventnegligible}
	\E\left|X\I_{\cC_n^c}\right|\leq\left\Vert X\I_{\cC_n^c}\right\Vert_{L^2}
	\leq n^K\P\left(\cC_n^c\right)^{1/2} = O\left(n^{-k}\right).
\end{equation}
So $X$ and $X\I_{\cC_n}$ have centred versions that differ by $O(n^{-k})$ in $L^2$. In
particular they have the same standard deviation up to $O(n^{-k})$, which is
$o(\sigma_n)$, because $\mu\leq n$ and $\limsup p_n<1$ give $\sigma_n\geq cn^{-1/2}$.

\section{A central limit theorem for the inverse participation ratio}\label{sec:ipr}
By~\eqref{eq:IPRasratio} the inverse participation ratio is an explicit rational
function of the pair $(S_1,T)$ of graph counts. We expand this function around
$(\E S_1,\E T)$ and show that the quadratic remainder is negligible on the scale
$\sigma_n$. The linearisation has an exact Hoeffding decomposition, which gives its
variance in closed form (Lemma~\ref{lem:varianceQ}). Its second-order part is a clean
quadratic form, and de Jong's theorem gives its limit law.

Throughout this section we write $p\defeq p_n$,
\begin{equation}\label{eq:fdef}
	f(s,t) \defeq \frac{s^2}{s+2t},
	\qquad\text{so that}\qquad
	\IPR = f\left(S_1,T\right),
\end{equation}
and $\Delta S_1\defeq S_1-\E(S_1)$, $\Delta T\defeq T-\E(T)$. It is convenient to
abbreviate
\begin{equation}\label{eq:betadef}
	\beta \defeq 1+(n-2)p = 1 + \mu - 2p.
\end{equation}

Throughout this section $\mu\gg\log n$ and $\limsup_{n\to\infty}p_n<1$, as in
\namedthmref{B}.

\subsection{Expectation, and the linearisation}
\begin{lemma}[Expectation of the inverse participation ratio]\label{lem:expectationIPR}
	Under the hypotheses of \namedthmref{B},
	\begin{equation}\label{eq:EIPR}
		\E\left(\IPR\right) = \frac{n(n-1)p}{\beta} + O\left(\frac1\mu\right)
		= n + 1 - \frac{n}{\mu} + O\left(\frac{n}{\mu^2}\right).
	\end{equation}
	In particular $\E(\IPR)=n(1+O(\mu^{-1}))$.
\end{lemma}

\begin{remark}[The mean to second order]\label{rem:onemunusptwo}
	Expanding one order further,
	\begin{equation*}
		\E\left(\IPR\right) = n + 1 - \frac{n}{\mu} + \frac{n}{\mu^2}
		+ O\left(\frac{n}{\mu^3} + \frac1\mu\right).
	\end{equation*}
	Indeed, \eqref{eq:leadingterm} expands as $n+1-n/\mu+n(1-p_n)(1-2p_n)/\mu^2+O(n/\mu^3)$,
	and $n(1-p_n)(1-2p_n)/\mu^2=n/\mu^2+O(1/\mu)$ since $np_n=\mu$. The constant $1$ is
	absorbed by $O(n/\mu^2)$ only when $\mu^2=O(n)$. Up to the error term, the mean
	depends on $p_n$ only through $\mu$.
\end{remark}

\begin{proof}[Proof of Lemma~\ref{lem:expectationIPR}]
	A second-order Taylor expansion of $f$ around $(\E S_1,\E T)$ gives
	\begin{equation}\label{eq:taylor}
		\IPR = f\left(\E S_1,\E T\right) + Q_{\IPR} + \mathcal R,
	\end{equation}
	where
	\begin{equation}\label{eq:Qdef}
		Q_{\IPR} \defeq a\,\Delta S_1 + b\,\Delta T,
		\qquad
		a \defeq \partial_sf\left(\E S_1,\E T\right),
		\quad
		b \defeq \partial_tf\left(\E S_1,\E T\right),
	\end{equation}
	and~\eqref{eq:taylor} defines the remainder $\mathcal R$. By Lemma~\ref{lem:degreemoments},
	$\E S_1+2\E T=n(n-1)p\beta$, so the leading term is
	\begin{equation}\label{eq:leadingterm}
		f\left(\E S_1,\E T\right) = \frac{\left(n(n-1)p\right)^2}{n(n-1)p\,\beta}
		= \frac{n(n-1)p}{\beta},
	\end{equation}
	and with $n(n-1)p=n(\mu-p)$ and $\beta=\mu(1+(1-2p)/\mu)$, expanding in $1/\mu$ and
	using $np/\mu=1$ gives the second equality in~\eqref{eq:EIPR}. The linear term has mean zero. We bound $\mathcal R$ on $\cC_n$ and on
	its complement separately.

	On $\cC_n$ every degree lies in $[(1-\nu)\mu,(1+\nu)\mu]$, so $(S_1,T)$ lies in a box
	on which $S_1\asymp n\mu$ and $T\asymp n\mu^2$. For $n$ large the box contains
	$(\E S_1,\E T)$, and it is convex. Taylor's expansion therefore gives
	$\mathcal R=\tfrac12(\Delta S_1,\Delta T)\,\nabla^2f(\xi)\,(\Delta S_1,\Delta T)^t$ for some
	$\xi$ in the box, with
	\begin{equation}
		\partial_s^2f = \frac{8t^2}{(s+2t)^3},
		\qquad
		\partial_s\partial_tf = -\frac{8st}{(s+2t)^3},
		\qquad
		\partial_t^2f = \frac{8s^2}{(s+2t)^3},
	\end{equation}
	and hence
	\begin{equation}\label{eq:hessianscales}
		\partial_s^2f(\xi) = O\left(\frac{1}{n\mu^2}\right),
		\qquad
		\partial_s\partial_tf(\xi) = O\left(\frac{1}{n\mu^3}\right),
		\qquad
		\partial_t^2f(\xi) = O\left(\frac{1}{n\mu^4}\right).
	\end{equation}
	By Lemma~\ref{lem:degreemoments}, $\E|\Delta S_1|^2=O(n\mu)$,
	$\E|\Delta T|^2=O(n\mu^3)$, and by Cauchy--Schwarz $\E|\Delta S_1\Delta T|=O(n\mu^2)$, whence
	\begin{equation}\label{eq:remainderEbound}
		\E\left(\left|\mathcal R\right|\I_{\cC_n}\right)
		= O\left(\frac{n\mu}{n\mu^2}+\frac{n\mu^2}{n\mu^3}+\frac{n\mu^3}{n\mu^4}\right)
		= O\left(\frac1\mu\right).
	\end{equation}
	On $\cC_n^c$ we use crude deterministic bounds. By Cauchy--Schwarz,
	$S_1^2\leq nS_2$, and by the convention on the graph with no edges, $0\leq\IPR\leq n$. Also $f(\E S_1,\E T)\leq n$, $a=O(1)$,
	$b=O(\mu^{-1})$, $|\Delta S_1|\leq n^2$ and $|\Delta T|\leq n^3$. Hence
	$|\mathcal R|\leq Cn^3$, and Lemma~\ref{lem:goodevent} with $k=4$ gives
	$\E(|\mathcal R|\I_{\cC_n^c})=O(n^{-1})$. So $\E|\mathcal R|=O(\mu^{-1})$, which together with~\eqref{eq:leadingterm} proves the lemma.
\end{proof}

\subsection{The Hoeffding decomposition of the linearisation}
The linearisation $Q_{\IPR}$ is a quadratic polynomial in the edge indicators. Its Hoeffding
decomposition gives both the variance and the limit law. Let $\xi_e\in\{0,1\}$, $e\in\binom{V}{2}$, be the edge indicators, and put
\begin{equation}\label{eq:etadef}
	\eta_e \defeq \xi_e - p, \qquad v \defeq p(1-p) = \E\left(\eta_e^2\right),
	\qquad L \defeq \sum_{e}\eta_e,
\end{equation}
and let
\begin{equation}\label{eq:T2def}
	T_2 \defeq \sum_{\substack{\{e,f\}:\ e\neq f\\ e\cap f\neq\emptyset}} \eta_e\eta_f
\end{equation}
be the sum over unordered pairs of distinct edges sharing a vertex. Thus $L$ lies in the
first Hoeffding space and $T_2$, having no diagonal terms and centred factors, lies in
the second.

\begin{lemma}[Hoeffding decomposition of $Q_{\IPR}$]\label{lem:hoeffdingQ}
	With $Q_{\IPR}$ as in~\eqref{eq:Qdef} and $\beta$ as in~\eqref{eq:betadef}, exactly and for
	every $n$ and $p$,
	\begin{equation}\label{eq:Qhoeffding}
		Q_{\IPR} = \frac{2}{\beta^2}\left(L - T_2\right).
	\end{equation}
	The two summands are orthogonal in $L^2$, and
	\begin{equation}\label{eq:LT2var}
		\Var(L) = \binom n2 v,
		\qquad
		\Var\left(T_2\right) = n\binom{n-1}{2}v^2.
	\end{equation}
\end{lemma}

\begin{proof}
	Write $D_x\defeq d_x-(n-1)p=\sum_{e\ni x}\eta_e$, so that $\sum_xD_x=2L$. Then
	$S_1=n(n-1)p+2L$, whence $\Delta S_1=2L$. Expanding $d_x^2$ and collecting,
	\begin{equation}\label{eq:Dsquares}
		\sum_{x}D_x^2 = \sum_x\sum_{e,f\ni x}\eta_e\eta_f
		= 2\sum_e\eta_e^2 + 2T_2,
	\end{equation}
	the factor $2$ in the first term because every edge is counted at each of its two
	endpoints. Here the Bernoulli identity $\xi_e^2=\xi_e$ gives
	\begin{equation}\label{eq:etasquare}
		\eta_e^2 - v = (1-2p)\,\eta_e,
	\end{equation}
	so $\sum_e\eta_e^2$ contributes only a multiple of $L$ and no second-order
	component. Since
	$2T=S_2-S_1$ with $S_2\defeq\sum_xd_x^2$, and
	$S_2=n(n-1)^2p^2+2(n-1)p\sum_xD_x+\sum_xD_x^2$, combining~\eqref{eq:Dsquares}
	and~\eqref{eq:etasquare} gives
	\begin{equation}
		\Delta S_2 = \left(4(n-1)p + 2(1-2p)\right)L + 2T_2 .
	\end{equation}
	Now $\IPR=S_1^2/S_2$, and since $S_2=S_1+2T$ is a linear change of variables the
	linearisation is unchanged by computing it in $(S_1,S_2)$ rather than in $(S_1,T)$.
	The coefficients there are $2\E S_1/\E S_2=2/\beta$ and $-(\E S_1/\E S_2)^2=-1/\beta^2$, using
	$\E S_2=\beta\,\E S_1$. Hence
	\begin{equation}
		Q_{\IPR} = \frac{2}{\beta}\,\Delta S_1 - \frac{1}{\beta^2}\,\Delta S_2
		= \left(\frac{4}{\beta} - \frac{4(n-1)p+2(1-2p)}{\beta^2}\right)L
		- \frac{2}{\beta^2}T_2 ,
	\end{equation}
	and the bracket equals $\beta^{-2}\left(4\beta-4(n-1)p-2+4p\right)
	=\beta^{-2}\left(4+4(n-2)p-4(n-1)p-2+4p\right)=2\beta^{-2}$,
	which is~\eqref{eq:Qhoeffding}. Orthogonality is the orthogonality of the Hoeffding
	spaces: every monomial of $T_2$ contains two distinct centred factors, so
	$\E(\eta_eT_2)=0$ for each $e$. Finally $\Var(L)=\binom n2v$ because the $\eta_e$ are
	independent and centred, and $\Var(T_2)=v^2$ times the number of unordered pairs of
	distinct adjacent edges, which is $n\binom{n-1}{2}$: distinct pairs $\{e,f\}$ and
	$\{e',f'\}$ are uncorrelated, since if they differ in an edge that edge appears to
	the first power.
\end{proof}

\subsection{The variance of the linearisation, in closed form}
From~\eqref{eq:fdef},
\begin{equation}
	\partial_sf(s,t) = \frac{s(s+4t)}{(s+2t)^2},
	\qquad
	\partial_tf(s,t) = -\frac{2s^2}{(s+2t)^2},
\end{equation}
and evaluating at $(\E S_1,\E T)$, where $\E S_1=n(n-1)p$ and
$\E S_1+2\E T=n(n-1)p\,\beta$ and hence $\E S_1+4\E T=n(n-1)p(2\beta-1)$,
\begin{equation}\label{eq:abclosed}
	a = \frac{2\beta-1}{\beta^2},
	\qquad
	b = -\frac{2}{\beta^2}.
\end{equation}

\begin{lemma}[Variance of the linearisation]\label{lem:varianceQ}
	With $Q_{\IPR}$ as in~\eqref{eq:Qdef} and $\beta$ as in~\eqref{eq:betadef}, exactly,
	\begin{equation}\label{eq:varQclosed}
		\Var(Q_{\IPR}) = \frac{2n(n-1)p(1-p)\left[1+(n-2)p(1-p)\right]}{\beta^4}.
	\end{equation}
	Consequently, if $\mu\to\infty$ and $\limsup p_n<1$,
	\begin{equation}\label{eq:varQasymp}
		\Var(Q_{\IPR}) = \frac{2n(1-p)^2}{\mu^2}\left(1+O\left(\frac1\mu\right)\right)
		= \sigma_n^2\left(1+O\left(\frac1\mu\right)\right).
	\end{equation}
\end{lemma}

\begin{proof}
	By Lemma~\ref{lem:hoeffdingQ} the two summands of~\eqref{eq:Qhoeffding} are
	orthogonal, so by~\eqref{eq:LT2var}
	\begin{equation}\label{eq:varQhoeff}
		\Var(Q_{\IPR}) = \frac{4}{\beta^4}\left(\binom n2 v + n\binom{n-1}{2}v^2\right)
		= \frac{2n(n-1)v\left[1+(n-2)v\right]}{\beta^4},
	\end{equation}
	which is~\eqref{eq:varQclosed}. For~\eqref{eq:varQasymp} use $(n-2)p=\mu-2p$: the
	numerator is $2n\mu(1-p)\big(\mu(1-p)+1-2p(1-p)\big)(1-n^{-1})$ and the denominator
	is $\mu^4(1+(1-2p)/\mu)^4$, and since $\limsup p_n<1$ makes $1-p$ bounded below, both
	corrections are $1+O(\mu^{-1})$.
\end{proof}

\begin{remark}[The factor $(1-p_n)^2$]\label{rem:onemunusp}
	Expanding $\Var(Q_{\IPR})=a^2\Var(S_1)+b^2\Var(T)+2ab\Cov(S_1,T)$ with~\eqref{eq:abclosed},
	the three summands are $8n(1-p)/\mu$, $8n(1-p)/\mu$ and $-16n(1-p)/\mu$, each up to
	$O(n/\mu^2)$. They cancel to leading order, so a term by term expansion must be
	carried one order further. The closed form~\eqref{eq:varQclosed} gives the answer
	directly.
\end{remark}

\begin{remark}[The degenerate component dominates the linearisation]\label{rem:degenerate}
	By~\eqref{eq:varQhoeff}, the two summands of the bracket in~\eqref{eq:varQclosed}
	are the first- and second-order Hoeffding components of $Q_{\IPR}$, and
	\begin{equation}\label{eq:degenerateratio}
		\frac{\Var\left(2L/\beta^2\right)}{\Var(Q_{\IPR})} = \frac{1}{1+(n-2)v}
		= \left(1+o(1)\right)\frac{1}{\mu(1-p)} \longrightarrow 0 .
	\end{equation}
	So $\sigma_n^2$ comes from the second-order part $T_2$. In particular, the limit law
	of $Q_{\IPR}$ does not follow from a joint central limit theorem for $(\Delta S_1,\Delta T)$,
	such as Theorem~6 of Janson and Nowicki~\cite{janson1991asymptotic}. The joint limit
	is governed by the first-order projections, and these cancel in $Q_{\IPR}$.
	By~\eqref{eq:Dsquares}, $T_2=\tfrac12\sum_xD_x^2-\sum_e\eta_e^2$ with
	$D_x=d_x-(n-1)p$. Up to a first-order term, the fluctuation of $\IPR$ is therefore the
	fluctuation of the degree variance $\sum_x(d_x-\bar d)^2$.
\end{remark}

\subsection{The second-order chaos is asymptotically normal}
By Lemma~\ref{lem:hoeffdingQ} and Remark~\ref{rem:degenerate} it remains to treat
$T_2$. Write $N\defeq\binom n2$ and let $\mathcal A$ be the $N\times N$ adjacency matrix of the
line graph of the complete graph $K_n$, that is $\mathcal A_{ef}=1$ if $e\neq f$ share a vertex
and $\mathcal A_{ef}=0$ otherwise, so that
\begin{equation}\label{eq:T2quadratic}
	T_2 = \sum_{e<f}\mathcal A_{ef}\,\eta_e\eta_f = \frac12\,\eta^t\mathcal A\eta ,
	\qquad \eta\defeq\left(\eta_e\right)_{e}.
\end{equation}
This is a clean, or completely degenerate, quadratic form: the $\eta_e$ are independent and centred and $\mathcal A$ has
zero diagonal, so $\E(T_2\mid\eta_e)=0$ for every $e$. Such forms need not be
asymptotically normal. Theorem~1 of de Jong~\cite{dejong1990clt} applies to
$W=\sum_IW_I$ with fixed degree $d$ in the Hoeffding decomposition and $\Var(W)=1$. It
gives $W\to\cN(0,1)$ in distribution if $\E(W^4)\to3$ and
$\max_i\sigma_i^2\to0$, where $\sigma_i^2\defeq\sum_{I\ni i}\Var(W_I)$. The theorem is
formulated for triangular arrays of clean generalised $U$-statistics of fixed degree.
For each $n$ the underlying variables are independent, and they and the summands $W_I$
may depend on $n$. Our $\eta_e$ are bounded, so it remains to verify the fourth-moment
and maximal-influence conditions. The next lemma does this for $W=T_2/\mathrm{sd}(T_2)$
with $d=2$.

\begin{lemma}[The fourth-moment condition]\label{lem:fourthmoment}
	Let $\mu\to\infty$ and $\limsup_{n\to\infty}p_n<1$. Then
	\begin{equation}\label{eq:fourthmoment}
		\frac{\E\left(T_2^4\right)}{\Var\left(T_2\right)^2} \longrightarrow 3,
		\qquad\text{and}\qquad
		\max_{e}\ \frac{1}{\Var\left(T_2\right)}\sum_{f}\mathcal A_{ef}\Var\left(\eta_e\eta_f\right)
		= \frac{4}{n(n-1)}.
	\end{equation}
\end{lemma}

\begin{proof}
	The line graph of $K_n$ is the triangular graph $T(n)$. It is strongly regular with
	parameters $(\binom n2, 2(n-2), n-2, 4)$. Its eigenvalues are $2(n-2)$ with
	multiplicity $1$, then $n-4$ with multiplicity $n-1$, and $-2$ with multiplicity
	$n(n-3)/2$. In particular $\mathcal A$ is $2(n-2)$-regular, so
	\begin{equation}\label{eq:traces}
		\tr\left(\mathcal A^2\right) = 2N(n-2) = n(n-1)(n-2),
		\qquad
		\tr\left(\mathcal A^4\right) = \left(1+o(1)\right)n^5,
	\end{equation}
	the second by summing the fourth powers of the three eigenvalues against their
	multiplicities, where the term $(n-1)(n-4)^4$ dominates. The second assertion
	of~\eqref{eq:fourthmoment} is immediate: the displayed sum equals $2(n-2)v^2$,
	while $\Var(T_2)=\tfrac12v^2\tr(\mathcal A^2)=N(n-2)v^2$ by~\eqref{eq:LT2var}
	and~\eqref{eq:traces}, and the ratio is $2/N=4/(n(n-1))$.

	For the first, let $\mathcal E$ be the edge set of $T(n)$, so that
	$|\mathcal E|=N(n-2)$ and $\Var(T_2)=|\mathcal E|v^2$. For $\varepsilon=\{e,f\}\in\mathcal E$
	put $Y_\varepsilon\defeq\eta_e\eta_f$, so that $T_2=\sum_{\varepsilon\in\mathcal E}Y_\varepsilon$
	and
	\begin{equation*}
		\E\left(T_2^4\right) = \sum_{\varepsilon_1,\dots,\varepsilon_4\in\mathcal E}
		\E\left(Y_{\varepsilon_1}Y_{\varepsilon_2}Y_{\varepsilon_3}Y_{\varepsilon_4}\right).
	\end{equation*}
	The four edges $\varepsilon_1,\dots,\varepsilon_4$ form a multigraph $\Gamma$ on the
	vertex set of $T(n)$, and the expectation is $\prod_e\E(\eta_e^{k_e})$, where $k_e$ is
	the degree of $e$ in $\Gamma$. Since the $\eta_e$ are centred, the term vanishes
	unless $k_e\geq2$ for every vertex $e$ of $\Gamma$. The degrees sum to $8$, so
	$\Gamma$ has at most four vertices, and its degree sequence is $(2,2,2,2)$,
	$(4,2,2)$, $(3,3,2)$ or $(4,4)$. A multigraph with four edges and one of these degree
	sequences is a disjoint union of two doubled edges or a $4$-cycle, two doubled edges
	sharing a vertex, a triangle with one doubled edge, or a quadruple edge, respectively.
	$T(n)$ has no loops, because $\mathcal A_{ee}=0$.

	These are all the cases. A $4$-tuple $(\varepsilon_1,\dots,\varepsilon_4)$
	determines $\Gamma$, and its expectation depends on the tuple only through the
	degrees $k_e$. Repeated entries $\varepsilon_i=\varepsilon_j$ appear as multiple
	edges of $\Gamma$, and distinct edges of $T(n)$ are distinct pairs $\{e,f\}$, so
	coincidences among the monomials $Y_{\varepsilon_i}$ create no further case. All
	counts below are of ordered $4$-tuples, and the constants absorb the number of
	orderings of a given multigraph. Write $m_3\defeq\E(\eta_e^3)$ and
	$m_4\defeq\E(\eta_e^4)$. Since $|\eta_e|\leq1$, we have $|m_3|\leq v$ and $m_4\leq v$.
	Table~\ref{tab:shapes} lists the five shapes. The last column uses
	$\Var(T_2)^2\asymp v^4n^6$ and $v\asymp\mu/n$, which hold under
	$\limsup p_n<1$.
	\begin{table}[htbp]
		\centering\small
		\begin{tabular}{lllll}
			\hline
			\textbf{Degrees} & \textbf{Shape of $\Gamma$} & \textbf{Value}
			& \textbf{Number} & \textbf{Ratio} \\
			\hline
			(i) $(2,2,2,2)$ & two disjoint double edges & $v^4$
			& $3|\mathcal E|^2+O(n|\mathcal E|)$ & $3+O(n^{-1})$ \\
			(ii) $(2,2,2,2)$ & $4$-cycle & $v^4$ & $O(\tr(\mathcal A^4))=O(n^5)$
			& $O(n^{-1})$ \\
			(iii) $(4,2,2)$ & two adjacent double edges & $v^2m_4\leq v^3$
			& $O(n|\mathcal E|)$ & $O((n\mu)^{-1})$ \\
			(iv) $(3,3,2)$ & triangle with one doubled edge & $v\,m_3^2\leq v^3$
			& $O(n|\mathcal E|)$ & $O((n\mu)^{-1})$ \\
			(v) $(4,4)$ & quadruple edge & $m_4^2\leq v^2$ & $|\mathcal E|$
			& $O((n\mu^2)^{-1})$ \\
			\hline
		\end{tabular}
		\caption{The multigraphs $\Gamma$ that contribute to $\E(T_2^4)$, the value of each
		$4$-tuple, the number of ordered $4$-tuples, and the ratio of the total
		contribution to $\Var(T_2)^2$.}
		\label{tab:shapes}
	\end{table}
	Every vertex of $T(n)$ has degree $2(n-2)$, so every edge of $T(n)$ shares an
	endpoint with fewer than $4(n-2)$ other edges of $T(n)$. Shape~(i)
	therefore contributes $3|\mathcal E|^2v^4=3\Var(T_2)^2$ up to an error of at most
	$12n|\mathcal E|v^4$. The number of ordered $4$-tuples of shape~(ii) is at most
	$C\tr(\mathcal A^4)$. Shapes~(iii) and~(iv) each have at most $Cn|\mathcal E|$
	ordered $4$-tuples, since every edge of $T(n)$ lies in at most $n$ triangles, and
	shape~(v) has $|\mathcal E|$. With~\eqref{eq:traces} and $|\mathcal E|\leq n^3$,
	\begin{equation*}
		\left|\E\left(T_2^4\right)-3\Var\left(T_2\right)^2\right|
		\leq C\left(v^4n^5+v^3n^4+v^2n^3\right).
	\end{equation*}
	Since $\Var(T_2)^2\geq cv^4n^6$ and $v\asymp p_n=\mu/n$ under $\limsup p_n<1$,
	\begin{equation*}
		\left|\frac{\E\left(T_2^4\right)}{\Var\left(T_2\right)^2}-3\right|
		= O\left(\frac1n+\frac{1}{n\mu}+\frac{1}{n\mu^2}\right),
	\end{equation*}
	which is the first assertion of~\eqref{eq:fourthmoment}.
\end{proof}

\subsection{Proof of Theorem~B}
\begin{proof}[Proof of \namedthmref{B}]
	By Lemma~\ref{lem:hoeffdingQ}, $Q_{\IPR}=2\left(L-T_2\right)/\beta^2$, and
	by~\eqref{eq:degenerateratio} the first summand satisfies
	\begin{equation}\label{eq:Lnegligible}
		\frac{\Var\left(2L/\beta^2\right)}{\sigma_n^2}
		= \left(1+O\left(\frac1\mu\right)\right)\frac{1}{1+(n-2)v}
		= O\left(\frac{1}{\mu}\right) \longrightarrow 0,
	\end{equation}
	so $2L/(\beta^2\sigma_n)\to0$ in $L^2$ and hence in probability. It therefore
	suffices to prove
	\begin{equation}\label{eq:T2CLT}
		\frac{T_2}{\sqrt{\Var\left(T_2\right)}}
		\xrightarrow[n\to\infty]{d} \cN(0,1),
	\end{equation}
	since $2\sqrt{\Var(T_2)}/\left(\beta^2\sigma_n\right)\to1$ by
	Lemma~\ref{lem:varianceQ} and~\eqref{eq:Lnegligible}; the sign in
	$Q_{\IPR}=2(L-T_2)/\beta^2$ is immaterial because the limit is symmetric, and Slutsky's
	theorem then gives $Q_{\IPR}/\sigma_n\to\cN(0,1)$.

	Now $W=T_2/\mathrm{sd}(T_2)$ is a sum of terms $W_{\{e,f\}}=\mathcal A_{ef}\eta_e\eta_f/\mathrm{sd}(T_2)$
	of degree $2$ in the Hoeffding decomposition of the independent variables
	$(\eta_e)$, since the $\eta_e$ are centred. Lemma~\ref{lem:fourthmoment} gives
	$\E(W^4)\to3$ and $\max_e\sigma_e^2=4/(n(n-1))\to0$. Theorem~1
	of~\cite{dejong1990clt} gives~\eqref{eq:T2CLT}.

	It remains to remove the quadratic remainder. By~\eqref{eq:taylor} and
	Lemma~\ref{lem:expectationIPR},
	\begin{equation}
		\IPR - \E\left(\IPR\right) = Q_{\IPR} + \left(\mathcal R-\E(\mathcal R)\right),
	\end{equation}
	and by~\eqref{eq:remainderEbound} and the bound on $\cC_n^c$ that follows it,
	$\E|\mathcal R|=O(\mu^{-1})$. Hence
	\begin{equation}\label{eq:remaindervanishes}
		\frac{1}{\sigma_n}\E\left|\mathcal R-\E(\mathcal R)\right|
		\leq \frac{2}{\sigma_n}\E\left|\mathcal R\right|
		= \frac{\mu}{\sqrt{2n}\,(1-p)}\,O\left(\frac1\mu\right)
		= O\left(\frac{1}{\sqrt n}\right),
	\end{equation}
	using $\limsup p_n<1$. So $(\mathcal R-\E \mathcal R)/\sigma_n\to0$ in $L^1$, hence in probability, and
	Slutsky's theorem transfers the limit to $\IPR$. The expansion of $\E(\IPR)$ is
	Lemma~\ref{lem:expectationIPR}, and the variance of $Q_{\IPR}$ is
	Lemma~\ref{lem:varianceQ}.
\end{proof}

\section{An algebraic identity for the expected meeting time}\label{sec:resolvent}
This section contains no probability. Its identities hold for every finite chain for
which two independent copies meet almost surely; in particular, for every irreducible
aperiodic chain. They write the expected meeting time from stationarity as a scalar
functional whose leading term is the inverse participation ratio.

\subsection{A two-sided resolvent identity}
\begin{proposition}[Resolvent identity for the expected meeting time]\label{prop:quadraticform}
	Let $P$ be the transition matrix of a chain on $V$ with a strictly positive
	stationary distribution $\pi$, and assume that two independent copies of the chain meet almost surely from
	every starting pair, equivalently that the killed product chain $\mathcal Q$ below
	has spectral radius less than one. This holds in particular if $P$ is irreducible
	and aperiodic. Let $E$ be as in~\eqref{eq:Edef}, let $\hat P=\Pi^{1/2}P\Pi^{-1/2}$
	and set
	\begin{equation}\label{eq:Qtildedef}
		\widetilde Q \defeq E\left(\hat P\otimes\hat P\right)E,
		\qquad
		u = E\left(\sqrt\pi\otimes\sqrt\pi\right).
	\end{equation}
	Then $I-\widetilde Q$ is invertible and
	\begin{equation}\label{eq:tmeetsymident}
		t^\pi_{\mathrm{meet}} = u^t\left(I-\widetilde Q\right)^{-1}u.
	\end{equation}
\end{proposition}

\begin{proof}
	Write $\mathcal Q\defeq E(P\otimes P)E$ for the two-sided killed product chain and
	$\mathcal M_{xy}\defeq\E_{(x,y)}(\tau_{\mathrm{meet}})$. First-step analysis gives, for
	$x\neq y$,
	\begin{equation}
		\mathcal M_{xy} = 1 + \sum_{z\in V}\sum_{w\in V\setminus\{z\}} P_{xz}P_{yw}\mathcal M_{zw},
	\end{equation}
	and since $\mathcal M_{zz}=0$ the inner restriction $w\neq z$ may be dropped or reinstated at
	will. In vector form, $m\defeq\vek(\mathcal M)$ satisfies $m=E\mathbf 1_{n^2}+\mathcal Q m$, hence
	$m=(I-\mathcal Q)^{-1}E\mathbf 1_{n^2}$; the inverse exists by the assumed almost-sure
	absorption of the product chain killed on the diagonal. Averaging the start over
	$\pi\otimes\pi$,
	\begin{equation}\label{eq:tmeetprekill}
		t^\pi_{\mathrm{meet}} = \left(\pi\otimes\pi\right)^t\left(I-\mathcal Q\right)^{-1}E\mathbf1_{n^2}.
	\end{equation}
	Now $E$ is diagonal, so it commutes with $(\Pi\otimes\Pi)^{\pm1/2}$, and therefore
	\begin{equation}
		I - \mathcal Q = \left(\Pi\otimes\Pi\right)^{-1/2}\left(I-\widetilde Q\right)\left(\Pi\otimes\Pi\right)^{1/2}.
	\end{equation}
	Substituting into~\eqref{eq:tmeetprekill} and using
	$(\Pi\otimes\Pi)^{1/2}E\mathbf1_{n^2}=E(\Pi\otimes\Pi)^{1/2}\mathbf1_{n^2}=u$ gives
	\begin{equation}
		t^\pi_{\mathrm{meet}}
		= \left(\pi\otimes\pi\right)^t\left(\Pi\otimes\Pi\right)^{-1/2}
		\left(I-\widetilde Q\right)^{-1}u
		= \left(\sqrt\pi\otimes\sqrt\pi\right)^t\left(I-\widetilde Q\right)^{-1}u.
	\end{equation}
	Finally $(I-\widetilde Q)^{-1}u$ is supported off the diagonal, because
	$\widetilde Q=E\widetilde QE$ and $Eu=u$, so replacing
	$\sqrt\pi\otimes\sqrt\pi$ by $u=E(\sqrt\pi\otimes\sqrt\pi)$ changes nothing.
\end{proof}

\begin{remark}[Two-sided versus one-sided killing]\label{rem:twosided}
	The identity~\eqref{eq:tmeetsymident} differs from the one used
	in~\cite{vanbelle2024meeting}, where the killed generator is
	$I-(P\otimes P)E$ with the projection applied on one side only. The one-sided
	operator is not symmetrisable, and its analysis uses singular values and a
	perturbation argument. The two-sided operator $\widetilde Q$ is symmetric when the
	chain is reversible, and this gives the exact expansion below.
\end{remark}

\subsection{Removing the top singular mode}
The vector $\phi=\sqrt\pi\otimes\sqrt\pi$ is the top singular vector of
$\hat P\otimes\hat P$, with singular value $1$, and $u=E\phi$ is its image under the
killing. Write
\begin{equation}\label{eq:Kdef}
	\widetilde Q = uu^t + K,
	\qquad
	R_K \defeq \left(I-K\right)^{-1},
\end{equation}
Since $E$ is symmetric, $uu^t=E\phi\phi^tE$, and so
\begin{equation*}
	K = E\left(\hat P\otimes\hat P-\phi\phi^t\right)E .
\end{equation*}
So $K$ is the compression to off-diagonal functions of $\hat P\otimes\hat P$ with its top
singular mode removed. It is not $\widetilde Q$ with its own top singular mode removed.
Since $E$ is a contraction, $\Vert K\Vert\leq\Vert\hat P\otimes\hat P-\phi\phi^t\Vert$.

\begin{proposition}[Sherman--Morrison identity for the expected meeting time]\label{prop:shermanmorrison}
	Assume the hypotheses of Proposition~\ref{prop:quadraticform} and $\Vert K\Vert<1$.
	Then $R_K$ exists, $u^tR_Ku\neq1$ and
	\begin{equation}\label{eq:SM}
		t^\pi_{\mathrm{meet}} = \frac{u^tR_Ku}{1-u^tR_Ku}.
	\end{equation}
\end{proposition}

\begin{proof}
	$\Vert K\Vert<1$ gives the existence of $R_K$. By the matrix determinant lemma,
	$\det(I-\widetilde Q)=\det(I-K)\,(1-u^tR_Ku)$, and $I-\widetilde Q$ is invertible by
	Proposition~\ref{prop:quadraticform}, so $u^tR_Ku\neq1$. The Sherman--Morrison
	formula~\cite{sherman1949adjustment} gives
	\begin{equation}
		\left(I-\widetilde Q\right)^{-1} = \left(I-K-uu^t\right)^{-1}
		= R_K + \frac{R_Kuu^tR_K}{1-u^tR_Ku}.
	\end{equation}
	Substituting into~\eqref{eq:tmeetsymident},
	\begin{equation}
		t^\pi_{\mathrm{meet}} = u^tR_Ku + \frac{\left(u^tR_Ku\right)^2}{1-u^tR_Ku}
		= \frac{u^tR_Ku}{1-u^tR_Ku}. \qedhere
	\end{equation}
\end{proof}

The whole problem is now the scalar $u^tR_Ku$, and it can be expanded exactly.

\begin{lemma}[Exact expansion of the scalar]\label{lem:uRKu}
	Suppose $\Vert K\Vert<1$. Then
	\begin{equation}\label{eq:uRKu}
		u^tR_Ku = 1 - \Vert\pi\Vert_2^2 + \sum_{x\in V}\pi_x^2\sum_{y\in V}P_{xy}^2
		- \Vert\pi\Vert_2^4 + \delta,
		\qquad
		\delta \defeq u^tKR_KKu,
	\end{equation}
	and for the simple random walk on a graph the third term is
	$\sum_x\pi_x^2/d_x=1/\vol(G)$, so that
	\begin{equation}\label{eq:uRKuER}
		u^tR_Ku = 1 - \Vert\pi\Vert_2^2 + \frac{1}{\vol(G)} - \Vert\pi\Vert_2^4 + \delta.
	\end{equation}
\end{lemma}

\begin{proof}
	The resolvent identity $R_K=I+K+KR_KK$ gives
	\begin{equation}\label{eq:neumann}
		u^tR_Ku = \Vert u\Vert^2 + u^tKu + \delta,
	\end{equation}
	and $\Vert u\Vert^2=1-\Vert\pi\Vert_2^2$ by~\eqref{eq:unorm}. For the middle term,
	$K=\widetilde Q-uu^t$, so $u^tKu=u^t\widetilde Qu-\Vert u\Vert^4$ with
	\begin{equation}\label{eq:ufourth}
		\Vert u\Vert^4 = 1 - 2\Vert\pi\Vert_2^2 + \Vert\pi\Vert_2^4.
	\end{equation}
	Undoing the conjugation,
	\begin{equation}
		\begin{split}
			u^t\widetilde Qu
			&= \left(\sqrt\pi\otimes\sqrt\pi\right)^tE\left(\Pi\otimes\Pi\right)^{1/2}
			\left(P\otimes P\right)\left(\Pi\otimes\Pi\right)^{-1/2}
			E\left(\sqrt\pi\otimes\sqrt\pi\right)\\
			&= \left(\pi\otimes\pi\right)^tE\left(P\otimes P\right)E\mathbf1_{n^2}.
		\end{split}
	\end{equation}
	Writing $E=I-(I-E)$ twice and using $(\pi\otimes\pi)^t\mathbf1_{n^2}=1$,
	$(\pi\otimes\pi)^t(P\otimes P)\mathbf1_{n^2}=1$ and
	$(\pi\otimes\pi)^tE\mathbf1_{n^2}=1-\Vert\pi\Vert_2^2$, the only surviving cross term
	is
	\begin{equation}
		\left(\pi\otimes\pi\right)^t\left(I-E\right)\left(P\otimes P\right)\left(I-E\right)\mathbf1_{n^2}
		= \sum_{x\in V}\pi_x^2\sum_{y\in V}P_{xy}^2,
	\end{equation}
	giving $u^t\widetilde Qu=1-2\Vert\pi\Vert_2^2+\sum_x\pi_x^2\sum_yP_{xy}^2$.
	Subtracting~\eqref{eq:ufourth} yields
	\begin{equation}\label{eq:uKu}
		u^tKu = \sum_{x\in V}\pi_x^2\sum_{y\in V}P_{xy}^2 - \Vert\pi\Vert_2^4,
	\end{equation}
	and substituting into~\eqref{eq:neumann} proves~\eqref{eq:uRKu}. For the simple
	random walk $P_{xy}=A_{xy}/d_x$, so $\sum_yP_{xy}^2=1/d_x$ and
	$\sum_x\pi_x^2/d_x=\vol(G)^{-2}\sum_xd_x=1/\vol(G)$.
\end{proof}

\begin{remark}[The expansion needs no reversibility]\label{rem:nonreversible}
	Proposition~\ref{prop:quadraticform}, Proposition~\ref{prop:shermanmorrison} and
	Lemma~\ref{lem:uRKu} hold for every chain with a strictly positive stationary
	distribution for which two independent copies meet
	almost surely (in particular, every irreducible aperiodic chain). The reason is that
	$\phi=\sqrt\pi\otimes\sqrt\pi$ is a singular vector of $\hat P\otimes\hat P$:
	$\hat P$ always has
	$\sigma_1(\hat P)=1$ with left and right singular vector $\sqrt\pi$, whether or not
	$\hat P$ is symmetric, because $\hat P\sqrt\pi=\sqrt\pi$ and
	$\sqrt\pi^{\,t}\hat P=\sqrt\pi^{\,t}$ are exactly the statements that $P$ is
	stochastic and that $\pi$ is stationary. Consequently, when the singular value $1$
	is simple, $\hat P\otimes\hat P-\phi\phi^t$ is $\hat P\otimes\hat P$ with that singular
	mode removed, its norm is $\sigma_2(\hat P)$, and the bound
	$\Vert K\Vert\leq\sigma_2(\hat P)$ holds verbatim. Here $\sigma_2$ is the
	second singular value counted with multiplicity, so that
	$\sigma_2(\hat P)=\Vert\hat P-\sqrt\pi\sqrt\pi^{\,t}\Vert$. If the singular value $1$
	is not simple, the bound reads $\Vert K\Vert\leq1$ and gives nothing. All
	quantitative applications below concern the reversible walk on $G(n,p_n)$ and are
	not affected.
\end{remark}

\subsection{The size of the remainder}
On the good event the four explicit terms of~\eqref{eq:uRKuER} have sizes $1$,
$n^{-1}$, $(n\mu)^{-1}$ and $n^{-2}$. The next lemma places $\delta$ below all but the
last.

\begin{lemma}[Magnitude of the remainder]\label{lem:deltabound}
	Let $G$ satisfy $\lambda_\star=\sigma_2(\hat P)<1$, so that $G$ is connected and
	non-bipartite. The walk is reversible, so $\hat P$ and hence $K$ are symmetric. Then $\Vert K\Vert\leq\lambda_\star$,
	\begin{equation}
		\frac{1}{1+\lambda_\star}\,I \preceq R_K \preceq \frac{1}{1-\lambda_\star}\,I,
	\end{equation}
	\begin{equation}\label{eq:deltasandwich}
		\frac{\Vert Ku\Vert^2}{1+\lambda_\star} \leq \delta
		\leq \frac{\Vert Ku\Vert^2}{1-\lambda_\star},
	\end{equation}
	and
	\begin{equation}\label{eq:Kucrude}
		\Vert Ku\Vert^2 \leq 2\lambda_\star^2\sum_{x\in V}\pi_x^3
			+ \lambda_\star^4\Vert\pi\Vert_2^2.
	\end{equation}
	In particular, on the good event $\cC_n$ of Definition~\ref{def:goodevent},
	\begin{equation}\label{eq:deltasize}
		\delta = O\left(\frac{1}{n\mu^2}\right),
		\qquad\text{hence}\qquad
		\frac{\delta}{\Vert\pi\Vert_2^4} = O\left(\frac{n}{\mu^2}\right).
	\end{equation}
\end{lemma}

The identities up to Lemma~\ref{lem:uRKu} hold for every $K$ with $\Vert K\Vert<1$.
The two-sided bound~\eqref{eq:deltasandwich} uses that $K$ is symmetric, so that $R_K$
is positive definite.

\begin{proof}
	Since $\phi$ is the top singular vector of $\hat P\otimes\hat P$ and
	$K=E\big(\hat P\otimes\hat P-\phi\phi^t\big)E$ by~\eqref{eq:Kdef}
	and~\eqref{eq:Qtildedef}, while $\Vert E\Vert\leq1$,
	\begin{equation}
		\Vert K\Vert \leq \sigma_2\left(\hat P\otimes\hat P\right)
		= \sigma_1\left(\hat P\right)\sigma_2\left(\hat P\right) = \lambda_\star.
	\end{equation}
	For the simple random walk $K$ is symmetric, so its spectrum lies in
	$[-\lambda_\star,\lambda_\star]$ and that of $R_K$ in
	$[(1+\lambda_\star)^{-1},(1-\lambda_\star)^{-1}]$; in particular $R_K\succ0$ and
	$\delta=(Ku)^tR_K(Ku)\geq0$, which gives~\eqref{eq:deltasandwich}.

	For~\eqref{eq:Kucrude}, use $Eu=u$ and $(\hat P\otimes\hat P)\phi=\phi$ to write
	\begin{equation}
		Ku = E\left(\hat P\otimes\hat P-\phi\phi^t\right)\left(u-\phi\right)
		= -E\left(\hat P\otimes\hat P-\phi\phi^t\right)\left(I-E\right)\phi,
	\end{equation}
	so $\Vert Ku\Vert\leq\Vert(\hat P\otimes\hat P-\phi\phi^t)(I-E)\phi\Vert$. Expand
	$(I-E)\phi=\sum_{i,j}c_{ij}\,v_i\otimes v_j$ in the eigenbasis $(v_i)$ of $\hat P$.
	Then
	\begin{equation}
		\left\Vert\left(\hat P\otimes\hat P-\phi\phi^t\right)(I-E)\phi\right\Vert^2
		= \sum_{(i,j)\neq(1,1)} c_{ij}^2\lambda_i^2\lambda_j^2
		\leq \lambda_\star^2\sum_{j}c_{1j}^2 + \lambda_\star^2\sum_ic_{i1}^2
		+ \lambda_\star^4\sum_{i,j}c_{ij}^2.
	\end{equation}
	Parseval gives $\sum_{i,j}c_{ij}^2=\Vert(I-E)\phi\Vert^2=\Vert\pi\Vert_2^2$, and
	$c_{1j}=\phi^t(I-E)(\sqrt\pi\otimes v_j)=v_j^t\pi^{3/2}$, so
	$\sum_jc_{1j}^2=\Vert\pi^{3/2}\Vert^2=\sum_x\pi_x^3$, and likewise for $c_{i1}$.

	On $\cC_n$ Lemma~\ref{lem:goodevent} gives $\lambda_\star=O(\mu^{-1/2})$,
	$\sum_x\pi_x^3\asymp n^{-2}$ and $\Vert\pi\Vert_2^2\asymp n^{-1}$, so
	$\Vert Ku\Vert^2=O(n^{-2}\mu^{-1})+O(n^{-1}\mu^{-2})=O(n^{-1}\mu^{-2})$, and
	$1-\lambda_\star\geq\tfrac12$ for $n$ large.
\end{proof}

\begin{remark}[$\delta$ as a bias]\label{rem:biasnotremainder}
	The heuristic calculation of Remark~\ref{rem:proxyconstant}, together with
	Proposition~\ref{prop:doublybulk}, suggests
	\begin{equation}\label{eq:deltameasured}
		\E\left(\delta\right)\cdot n\mu^2 \approx \left(1-p_n\right)^2,
	\end{equation}
	so that the order in~\eqref{eq:deltasize} is attained. Then
	$\delta/\Vert\pi\Vert_2^4$ has size $n/\mu^2$, and $n/\mu^2\gg\sigma_n$ when
	$\mu\ll\sqrt n$. For this reason \namedthmref{A} subtracts
	$\E(t^\pi_{\mathrm{meet}})$, and Section~\ref{sec:transfer} bounds the fluctuation
	of $\delta$ rather than its size.
\end{remark}

\section{Transferring the fluctuations to the meeting time}\label{sec:transfer}
Combining Proposition~\ref{prop:shermanmorrison} with Lemma~\ref{lem:uRKu} and inverting,
\begin{equation}\label{eq:tmeetexpanded}
	t^\pi_{\mathrm{meet}} = \frac{1}{\Vert\pi\Vert_2^2} - 1
	+ \frac{1}{\Vert\pi\Vert_2^2}\sum_{k\geq1}\rho^k,
	\qquad
	\rho \defeq \frac{1}{\Vert\pi\Vert_2^2\vol(G)} - \Vert\pi\Vert_2^2
	+ \frac{\delta}{\Vert\pi\Vert_2^2},
\end{equation}
valid whenever $\Vert K\Vert<1$ and $|\rho|<1$. Indeed
$1-u^tR_Ku=\Vert\pi\Vert_2^2(1-\rho)$ by~\eqref{eq:uRKuER}, and
$t^\pi_{\mathrm{meet}}=(1-u^tR_Ku)^{-1}-1$ by~\eqref{eq:SM}. Writing out the first
power of $\rho$,
\begin{equation}\label{eq:tmeetthreeterms}
	t^\pi_{\mathrm{meet}} = \IPR - 2 + \underbrace{H}_{\text{degree functional}}
	+ \underbrace{\frac{\delta}{\Vert\pi\Vert_2^4}}_{\text{term 2}}
	+ \underbrace{\frac{1}{\Vert\pi\Vert_2^2}\sum_{k\geq2}\rho^k}_{\text{term 3}},
	\qquad
	H \defeq \frac{1}{\Vert\pi\Vert_2^4\vol(G)} = \frac{S_1^3}{S_2^2}.
\end{equation}
On $\cC_n$ one has $\Vert\pi\Vert_2^2\asymp n^{-1}$ and $\vol(G)\asymp n\mu$, so
$|\rho|=O(\mu^{-1})$ by Lemma~\ref{lem:deltabound}. The three correction terms therefore
have sizes $n/\mu$, $n/\mu^2$ and $n/\mu^2$. For $\mu\ll\sqrt n$ all three exceed
$\sigma_n\asymp\sqrt n/\mu$, and $H$ exceeds it for every $\mu\ll n$. A bound on their
size therefore does not suffice. We show instead that their fluctuations are
$o(\sigma_n)$. Table~\ref{tab:scales} summarises the scales.

The degree functional $H$ is a rational function of $S_1$ and $S_2$. On a box that
contains $(S_1,S_2)$ with high probability, the mean value theorem controls its
fluctuation (Lemmas~\ref{lem:smoothdegree} and~\ref{lem:degreechannels}). Term 3 is a
smooth function of $S_1$, $S_2$ and $\delta$ with small derivatives
(Lemma~\ref{lem:term3}). Term 2 splits as $\delta=\Vert Ku\Vert^2+\Stail$
by~\eqref{eq:Stail}. The proxy $\Vert Ku\Vert^2$ has an exact formula
(Lemma~\ref{lem:Kuexact}), and the Efron--Stein inequality shows that it concentrates
on the scale $o(\sigma_n)$ (Lemma~\ref{lem:proxyconcentration}). A bound on the size of
the tail gives $|\Stail|=O(n^{-1}\mu^{-3})$ with high probability
(Proposition~\ref{prop:doublybulk}), which suffices only for $\mu\gg n^{1/4}$. We
therefore bound its fluctuation instead (Theorem~\ref{thm:tailconcentration}):
\begin{equation}\label{eq:whatisleft}
	\mathrm{sd}\left(\Stail\right) = O\left(\frac{1}{n^{3/2}\mu^{3/2}}\right).
\end{equation}
The proof bounds the influence of a single edge by the Efron--Stein inequality and
does not expand $R_K$ (Section~\ref{sec:tailconc}).

A heuristic calculation (Remark~\ref{rem:biasnotremainder}) suggests that the size of
term 2 is attained, with $\E(\delta)\,n\mu^2\to(1-p)^2$ when $p_n\to p$. The mean of $H$ can be expanded explicitly. A central limit theorem
with an explicit centring constant would in addition require the expansion of
$\E(\delta)$. Subtracting $\E(t^\pi_{\mathrm{meet}})$ needs neither, because only the fluctuation of
the remainder enters.

\begin{table}[htbp]
	\centering
	\begin{tabular}{lllll}
		\hline
		\textbf{Contribution} & \textbf{Size} & \textbf{Fluctuation}
		& \textbf{Size $o(\sigma_n)$} & \textbf{Centred $o(\sigma_n)$} \\
		\hline
		$\IPR$ (main term) & $n$ & $\sigma_n = \sqrt{2n}(1-p_n)/\mu$ & & \\
		degree functional $H$ & $n/\mu$ & $\sqrt n/\mu^{3/2}$ & never & $\mu\gg\log n$ \\
		higher powers of $\rho$ & $n/\mu^2$ & $o(\sigma_n)$ & $\mu\gg\sqrt n$ & $\mu\gg\log n$ \\
		$\Vert Ku\Vert^2/\Vert\pi\Vert_2^4$ & $n/\mu^2$ & $o(\sigma_n)$ & $\mu\gg\sqrt n$ & $\mu\gg\log n$ \\
		$\Stail/\Vert\pi\Vert_2^4$ & $n/\mu^3$ & $\sqrt n/\mu^{3/2}$ & $\mu\gg n^{1/4}$ & $\mu\gg\log n$ \\
		\hline
	\end{tabular}
	\caption{Scales of the contributions to $t^\pi_{\mathrm{meet}}$ for $\mu\gg\log n$
	and $\limsup p_n<1$. The sizes are upper bounds that hold with high probability.
	The size $n/\mu^3$ in the last row is the bound of
	Proposition~\ref{prop:doublybulk}, proved for $\mu\leq\sqrt n$. For
	$\mu>\sqrt n$ the cruder bound $n/\mu^2$ of the third and fourth rows applies, and
	it is already $o(\sigma_n)$. ``Never'' means that $n/\mu\gg\sigma_n$ throughout the
	regime of \namedthmref{A}.}
	\label{tab:scales}
\end{table}

\subsection{The degree functionals}
The degree functionals are smooth functions of $(S_1,S_2)$. On $\cC_n$ the point
$(S_1,S_2)$ lies in a fixed box, and the mean value theorem replaces the delta method.

\begin{lemma}[Smooth functions of the degree sums]\label{lem:smoothdegree}
	Let $\mu\gg\log n$, let $\nu\in(0,\frac12)$ be as in Definition~\ref{def:goodevent},
	and let
	\begin{equation}\label{eq:degreebox}
		\mathcal B \defeq \left[(1-\nu)n\mu,(1+\nu)n\mu\right]
		\times\left[(1-\nu)^2n\mu^2,(1+\nu)^2n\mu^2\right].
	\end{equation}
	Let $h$ be continuously differentiable on $\mathcal B$ with $|\partial_1h|\leq a$
	and $|\partial_2h|\leq b$ there, and suppose that $|h|\leq n^{K}$ on $\mathcal B$
	and at every value of $(S_1,S_2)$, for a fixed $K$. Then for every $k>0$
	\begin{equation}\label{eq:smoothdegree}
		\mathrm{sd}\left(h(S_1,S_2)\right)
		\leq C\left(a\sqrt{n\mu}+b\sqrt{n\mu^3}\right) + O\left(n^{-k}\right).
	\end{equation}
\end{lemma}

\begin{proof}
	On $\cF_\nu$ every degree lies in $[(1-\nu)\mu,(1+\nu)\mu]$, so
	$(S_1,S_2)\in\mathcal B$. By Lemma~\ref{lem:degreemoments},
	$z_0\defeq(\E S_1,\E S_2)=(n\mu,n\mu^2)(1+O(\mu^{-1}))$, so $z_0\in\mathcal B$ for $n$
	large. The box is convex, and the mean value theorem gives on $\cF_\nu$
	\begin{equation*}
		\left|h(S_1,S_2)-h(z_0)\right|
		\leq a\left|S_1-\E S_1\right| + b\left|S_2-\E S_2\right|.
	\end{equation*}
	The variance is at most the mean square distance to any constant, so
	\begin{equation*}
		\Var\left(h(S_1,S_2)\right)
		\leq 2a^2\Var(S_1) + 2b^2\Var(S_2) + 4n^{2K}\,\P\left(\cF_\nu^c\right).
	\end{equation*}
	By Lemma~\ref{lem:degreemoments}, $\Var(S_1)\leq2n\mu$ and, since $S_2=S_1+2T$,
	$\Var(S_2)\leq2\Var(S_1)+8\Var(T)=O(n\mu^3)$. Finally
	$\P(\cF_\nu^c)\leq\P(\cC_n^c)=O(n^{-k})$ for every $k$ by Lemma~\ref{lem:goodevent}.
\end{proof}

\begin{lemma}[Fluctuation of the degree functional]\label{lem:degreechannels}
	Let $\mu\gg\log n$ and $\limsup p_n<1$. Then, with $H$ as
	in~\eqref{eq:tmeetthreeterms},
	\begin{equation}\label{eq:Hfluct}
		\mathrm{sd}(H) = O\left(\frac{\sqrt n}{\mu^{3/2}}\right),
		\qquad\text{hence}\qquad
		\frac{H-\E(H)}{\sigma_n} \toP 0.
	\end{equation}
\end{lemma}

\begin{proof}
	Here $H=g(S_1,S_2)$ with $g(s_1,s_2)=s_1^3s_2^{-2}$, and $H\defeq0$ on the graph with
	no edges. Since $S_2\geq S_1^2/n$ by the Cauchy--Schwarz inequality, $H\leq n^2/S_1\leq n^2$
	for every graph. On $\mathcal B$,
	\begin{equation*}
		\left|\partial_1g\right| = \frac{3s_1^2}{s_2^2} \leq \frac{C}{\mu^2},
		\qquad
		\left|\partial_2g\right| = \frac{2s_1^3}{s_2^3} \leq \frac{C}{\mu^3}.
	\end{equation*}
	Lemma~\ref{lem:smoothdegree} gives
	$\mathrm{sd}(H)\leq C(\sqrt{n\mu}/\mu^2+\sqrt{n\mu^3}/\mu^3)+O(n^{-k})
	=O(\sqrt n\mu^{-3/2})$. Since $\sigma_n\asymp\sqrt n/\mu$ under $\limsup p_n<1$,
	the ratio is $O(\mu^{-1/2})$, and Chebyshev's inequality gives the claim.
\end{proof}

Products of a degree functional with a small random factor are handled by the
elementary bound
\begin{equation}\label{eq:productsd}
	\mathrm{sd}(XY) \leq \bar x\,\mathrm{sd}(Y) + \left|\E Y\right|\mathrm{sd}(X)
	\qquad\text{whenever }|X|\leq\bar x,
\end{equation}
which follows from $XY-\E X\,\E Y=X(Y-\E Y)+\E Y\,(X-\E X)$. We centre at the
deterministic constant $\E X\,\E Y$, not at $\E(XY)$. This is allowed because the
variance is at most the mean square distance to any constant. So with
$\Vert\cdot\Vert_{L^2}$ the norm of $L^2(\P)$,
\begin{equation*}
	\mathrm{sd}(XY) \leq \left\Vert XY-\E X\,\E Y\right\Vert_{L^2}
	\leq \left\Vert X(Y-\E Y)\right\Vert_{L^2} + \left|\E Y\right|\left\Vert X-\E X\right\Vert_{L^2}
	\leq \bar x\,\mathrm{sd}(Y) + \left|\E Y\right|\mathrm{sd}(X).
\end{equation*} We use it with
$X=\Vert\pi\Vert_2^{-4}=\IPR^2\leq n^2$, for which Lemma~\ref{lem:smoothdegree} applied to
$s_1^4s_2^{-2}$, with $|\partial_1|\leq Cn/\mu$ and $|\partial_2|\leq Cn/\mu^2$ on
$\mathcal B$, gives
\begin{equation}\label{eq:sdIPRsquared}
	\mathrm{sd}\left(\Vert\pi\Vert_2^{-4}\right) = O\left(n^{3/2}\mu^{-1/2}\right).
\end{equation}

We now treat term 2.

\subsection{Splitting the remainder}
Since $R_K=\sum_{k\geq0}K^k$ with $\Vert K\Vert\leq\lambda_\star<1$ and $K$ symmetric,
\begin{equation}\label{eq:Stail}
	\delta = u^tKR_KKu = \sum_{k\geq2}u^tK^ku = \Vert Ku\Vert^2 + \Stail,
	\qquad
	\Stail \defeq w^tKR_Kw,
	\qquad w \defeq Ku,
\end{equation}
and $|\Stail|\leq(1-\lambda_\star)^{-1}\Vert Kw\Vert\,\Vert w\Vert$. We treat the
proxy $\Vert Ku\Vert^2$ through an exact formula and the resolvent tail $\Stail$ through
operator norm estimates.

\begin{lemma}[An exact formula for the proxy]\label{lem:Kuexact}
	Let $\Pi=\diag(\pi)$, $B\defeq\hat P\Pi\hat P$, $C_A\defeq A^2$ and $c=\Vert\pi\Vert_2^2$.
	Then
	\begin{equation}\label{eq:Bdiag}
		B = \frac{1}{\vol(G)}D^{-1/2}A^2D^{-1/2},
		\qquad\text{so}\qquad
		B_{xx} = \frac{(C_A)_{xx}}{\vol(G)\,d_x} = \frac{1}{\vol(G)}
		\quad\text{for every }x\in V,
	\end{equation}
	\emph{deterministically}. Writing $W$ for the matrix with $\vek(W)=w=Ku$ and
	$U=\sqrt\pi\sqrt\pi^{\,t}-\Pi$ for the matrix of $u$,
	\begin{equation}\label{eq:wclosed}
		W = c\,U - B^\circ,
		\qquad B^\circ = B - \frac{1}{\vol(G)}I,
	\end{equation}
	and consequently
	\begin{equation}\label{eq:Kunormexact}
		\Vert Ku\Vert^2 = \frac{\Psi}{\vol(G)^2} - c^2 + \frac{2c}{\vol(G)} - c^3,
		\qquad
		\Psi \defeq \sum_{x\neq y}\frac{(C_A)_{xy}^2}{d_xd_y},
	\end{equation}
	and
	\begin{equation}\label{eq:uwexact}
		\left\langle U,B^\circ\right\rangle_F = c - \frac{1}{\vol(G)},
		\qquad
		\left\langle u,w\right\rangle = \frac{1}{\vol(G)} - c^2.
	\end{equation}
	Finally, writing $M\defeq\hat P-\sqrt\pi\sqrt\pi^{\,t}$ for the bulk part of $\hat P$
	and $q\defeq\pi^{3/2}=(\pi_x^{3/2})_{x\in V}$,
	\begin{equation}\label{eq:Bsplit}
		B = c\,\sqrt\pi\sqrt\pi^{\,t} + \sqrt\pi\left(Mq\right)^t
		+ \left(Mq\right)\sqrt\pi^{\,t} + M\Pi M,
	\end{equation}
	and
	\begin{equation}\label{eq:Kunormsplit}
		\Vert Ku\Vert^2 = 2\Vert Mq\Vert^2 + \Vert M\Pi M\Vert_F^2
		- \frac{n}{\vol(G)^2} + \frac{2c}{\vol(G)} - c^3.
	\end{equation}
	All these identities are exact, with no good event.
\end{lemma}

The proof is in Appendix~\ref{sec:appendixproofs}. The identity $B_{xx}=1/\vol(G)$
removes the term $n/\vol(G)^2$ from~\eqref{eq:Kunormexact}.

\begin{lemma}[Concentration of the proxy]\label{lem:proxyconcentration}
	Let $\mu\gg\log n$ and $\limsup p_n<1$. Then
	\begin{equation}\label{eq:proxysd}
		\mathrm{sd}\left(\Vert Ku\Vert^2\right) = o\left(\frac{1}{n^{3/2}\mu}\right),
		\qquad\text{hence}\qquad
		\frac{1}{\sigma_n}\left(\frac{\Vert Ku\Vert^2}{\Vert\pi\Vert_2^4}
		- \E\left(\frac{\Vert Ku\Vert^2}{\Vert\pi\Vert_2^4}\right)\right) \toP 0.
	\end{equation}
\end{lemma}

\begin{proof}
	On $\cC_n$, $\Vert Ku\Vert^2$ equals the right-hand side of~\eqref{eq:Kunormexact}.
	With the conventions below, both are bounded by $n^2$ on every graph, so
	by~\eqref{eq:badeventnegligible} their standard deviations differ by $O(n^{-k})$
	for every $k$. We therefore work with the right-hand side
	of~\eqref{eq:Kunormexact}. It has four terms. The last three are functions of
	$(S_1,S_2)$ alone: $c=S_2/S_1^2\in[n^{-1},1]$ and $\vol(G)=S_1$. On the graph with no
	edges we set $c\defeq1/n$ and $2c/S_1\defeq0$; otherwise $S_1\geq2$ and $2c/S_1\leq1$. On $\mathcal B$,
	$c\leq C/n$, $|\partial_1c|\leq C/(n^2\mu)$ and $|\partial_2c|\leq C/(n^2\mu^2)$, and
	$2c/S_1=2S_2/S_1^3$ has $|\partial_1|\leq C/(n^3\mu^2)$ and $|\partial_2|\leq C/(n^3\mu^3)$.
	Lemma~\ref{lem:smoothdegree} gives
	\begin{equation*}
		\mathrm{sd}(c^2) = O\left(n^{-5/2}\mu^{-1/2}\right),
		\qquad
		\mathrm{sd}(c^3) = O\left(n^{-7/2}\mu^{-1/2}\right),
		\qquad
		\mathrm{sd}(2c/S_1) = O\left(n^{-5/2}\mu^{-3/2}\right).
	\end{equation*}
	Each is $o(n^{-3/2}\mu^{-1})$, since $\mu^{1/2}/n\leq n^{-1/2}$.

	It remains to control $f\defeq\Psi/S_1^2$, with $f\defeq0$ on the graph with no
	edges and the convention $0/0=0$ in $\Psi$. Since $(C_A)_{xy}\leq\min(d_x,d_y)$, every
	summand of $\Psi$ is at most $1$, so $0\leq f\leq n^2$ for every graph. Let
	$\kappa\defeq C_1(\mu^2/n+\log n)$ and
	\begin{equation*}
		\mathcal K_n \defeq \cF_\nu\cap\left\{(C_A)_{xy}\leq\kappa\ \text{for all } x\neq y\right\}.
	\end{equation*}
	Each $(C_A)_{xy}$ with $x\neq y$ is $\mathrm{Bin}(n-2,p_n^2)$ with mean at most $\mu^2/n$.
	The Chernoff bound $\P((C_A)_{xy}\geq\kappa)\leq(e\,\E (C_A)_{xy}/\kappa)^\kappa$, a union
	bound over the pairs and Lemma~\ref{lem:goodevent} show that for every fixed $k$
	there is $C_1=C_1(k)$ with $\P(\mathcal K_n^c)=O(n^{-k})$.

	We apply the Efron--Stein inequality~\cite[Thm.~3.1]{boucheron2013concentration}
	over the $N=\binom n2$ edge indicators, as in the proof of
	Theorem~\ref{thm:tailconcentration} below. Let $f^{(e)}$ be the value of $f$ after
	resampling the indicator of the pair $e$, and let $\Delta$ be the largest value of
	$|f(G)-f(G')|$ over pairs of graphs $G,G'\in\mathcal K_n$ that differ in one pair. Let
	$\mathcal T_e$ be the event that the resampled indicator differs from the original,
	so that $\P(\mathcal T_e)=2p_n(1-p_n)\leq2p_n$. Pointwise,
	$|f-f^{(e)}|\,\I_{\{G,G^{(e)}\in\mathcal K_n\}}\leq\Delta\,\I_{\mathcal T_e}$. Off the event $\{G,G^{(e)}\in\mathcal K_n\}$ we have $|f-f^{(e)}|\leq n^2$, and this event fails with probability at
	most $2\P(\mathcal K_n^c)$, because resampling preserves the law of the graph. Hence
	\begin{equation}\label{eq:ESbudget}
		\Var(f) \leq \frac N2\left(2p_n\Delta^2+2n^4\,\P\left(\mathcal K_n^c\right)\right)
		\leq \frac{n\mu}{2}\,\Delta^2 + O\left(n^{-k}\right)\ \text{for every } k,
	\end{equation}
	and $\Var(f)=o(n^{-3}\mu^{-2})$ follows from $\Delta=o(n^{-2}\mu^{-3/2})$.

	Let $G,G'\in\mathcal K_n$ differ in the pair $e=\{a,b\}$, and mark the quantities of
	$G'$ with a prime. Then
	\begin{equation}\label{eq:fincrement}
		f'-f = \frac{\Psi'-\Psi}{S_1'^2} + \Psi\left(\frac{1}{S_1'^2}-\frac{1}{S_1^2}\right).
	\end{equation}
	On $\mathcal K_n$ we have $S_1,S_1'\geq(1-\nu)n\mu$ and
	$\Psi\leq((1-\nu)\mu)^{-2}\kappa\sum_{x,y}(C_A)_{xy}=((1-\nu)\mu)^{-2}\kappa\,S_2\leq Cn\kappa$.
	Since $|S_1'-S_1|=2$, the second term of~\eqref{eq:fincrement} is at most
	$Cn\kappa\cdot n^{-3}\mu^{-3}$. For the first, split
	\begin{equation*}
		\Psi'-\Psi = \sum_{x\neq y}\frac{(C_A')_{xy}^2-(C_A)_{xy}^2}{d_x'd_y'}
		+ \sum_{x\neq y}(C_A)_{xy}^2\left(\frac{1}{d_x'd_y'}-\frac{1}{d_xd_y}\right).
	\end{equation*}
	\emph{Common neighbours.} In $(C_A)_{xy}=\sum_zA_{xz}A_{zy}$ the indicator $A_{ab}$
	occurs only in the terms with $z=a$ and $b\in\{x,y\}$, or $z=b$ and $a\in\{x,y\}$. So
	$(C_A)_{xy}$ changes only for the ordered pairs $(b,y)$ and $(y,b)$ with
	$y\in N(a)\setminus\{b\}$, and $(a,y)$ and $(y,a)$ with $y\in N(b)\setminus\{a\}$,
	and then by exactly $1$. These neighbourhoods are the same in $G$ and $G'$, so there
	are at most $2(d_a+d_b)\leq4(1+\nu)\mu$ such pairs. Each contributes at most
	$(2\kappa+1)/((1-\nu)\mu)^2$, and the first sum is $O(\kappa/\mu)$.
	\emph{Degrees.} Only $d_a$ and $d_b$ change, by $1$, so the second sum runs over the
	pairs with $\{x,y\}\cap\{a,b\}\neq\emptyset$, and for these
	$|1/(d_x'd_y')-1/(d_xd_y)|\leq C\mu^{-3}$. Moreover
	$\sum_y(C_A)_{xy}^2\leq\kappa\sum_y(C_A)_{xy}\leq\kappa\sum_zA_{xz}d_z\leq C\kappa\mu^2$ for
	every $x$. So the second sum is $O(\kappa/\mu)$ as well.

	Hence $|\Psi'-\Psi|=O(\kappa/\mu)$, and with $S_1'^2\geq cn^2\mu^2$,
	\begin{equation*}
		\Delta = O\left(\frac{\kappa}{n^2\mu^3}\right)
		= O\left(\frac{1}{n^3\mu}\right) + O\left(\frac{\log n}{n^2\mu^3}\right).
	\end{equation*}
	Against the requirement $o(n^{-2}\mu^{-3/2})$ the two terms carry the factors
	$\mu^{1/2}/n\leq n^{-1/2}$ and $\log n/\mu^{3/2}$, and both tend to $0$ since
	$\mu\gg\log n$. This proves the first half of~\eqref{eq:proxysd}.

	For the second half, apply~\eqref{eq:productsd} with $X=\Vert\pi\Vert_2^{-4}\leq n^2$
	and $Y=\Vert Ku\Vert^2$. On $\cC_n$, $Y=O(n^{-1}\mu^{-2})$ by
	Lemma~\ref{lem:deltabound}, and $Y\leq\Vert u\Vert^2\leq1$ always, so
	$\E Y=O(n^{-1}\mu^{-2})$. With~\eqref{eq:sdIPRsquared},
	\begin{equation}
		\mathrm{sd}\left(\frac{\Vert Ku\Vert^2}{\Vert\pi\Vert_2^4}\right)
		\leq \underbrace{n^2\cdot o\left(n^{-3/2}\mu^{-1}\right)}_{o(\sigma_n)}
		+ \underbrace{O\left(n^{-1}\mu^{-2}\cdot n^{3/2}\mu^{-1/2}\right)}_{O(\sigma_n\mu^{-3/2})}
		= o\left(\sigma_n\right),
	\end{equation}
	and Chebyshev's inequality gives the claim.
\end{proof}

\begin{remark}[No delocalisation estimate]\label{rem:nodeloc}
	Lemma~\ref{lem:proxyconcentration} uses no information about the eigenvectors of
	$\hat P$. An expansion of $K^ku$ in the eigenbasis would require sup-norm bounds on
	the eigenvectors, and such bounds for sparse random graphs are not available in the
	whole regime $\mu\gg\log n$. We use instead that $u$ is an explicit degree functional. The
	tail $\Stail$ is treated in the same way.
\end{remark}

\subsection{The resolvent tail: the doubly-bulk bound}
Let $(v_i)_{i\in V}$ be an orthonormal eigenbasis of $\hat P$ with $v_1=\sqrt\pi$ and
eigenvalues $\lambda_i$, and decompose $\ell^2(V\times V)=\bigoplus_{i,j}\R(v_i\otimes v_j)$.
Call the line $\R(v_1\otimes v_1)$ the \emph{top} block, the span of $v_1\otimes v_j$ and
$v_i\otimes v_1$ with $i,j\geq2$ the \emph{mixed} block, and the span of $v_i\otimes v_j$
with $i,j\geq2$ the \emph{doubly-bulk} block. On these three blocks $\hat P\otimes\hat P$
acts by multiplication by $1$, by $\lambda_j$ and by $\lambda_i\lambda_j$ respectively, so
a vector supported on the doubly-bulk block is contracted by $\lambda_\star^2$ rather than
by $\lambda_\star$. We show that $w=Ku$ lies in this block up to a small error. The
proof of \namedthmref{A} does not use the next proposition. It explains why a bound on
the size of $\Stail$ reaches only $\mu\gg n^{1/4}$ (Remark~\ref{rem:whyquarter}), and its
estimate~\eqref{eq:qperp} enters the heuristic Remark~\ref{rem:proxyconstant}.

\begin{proposition}[The doubly-bulk bound]\label{prop:doublybulk}
	Let $D_x=d_x-(n-1)p_n$ and
	\begin{equation}\label{eq:Vevent}
		\mathcal V_n \defeq \left\{\sum_{x\in V}D_x^2\leq2n\mu\right\},
		\qquad\text{so that}\qquad
		\P\left(\mathcal V_n^c\right)\leq\frac8n.
	\end{equation}
	On $\cC_n\cap\mathcal V_n$, with $\lambda_\star\leq C_\star\mu^{-1/2}$, there is a
	constant $C$ with
	\begin{equation}\label{eq:doublybulk}
		\Vert Kw\Vert \leq \frac{C_\star^2}{\mu}\Vert w\Vert + \frac{C}{n\mu},
	\end{equation}
	and consequently, for $\mu\leq\sqrt n$,
	\begin{equation}\label{eq:Stailsize}
		\left|\Stail\right| \leq \frac{\Vert Kw\Vert\,\Vert w\Vert}{1-\lambda_\star}
		= O\left(\frac{1}{n\mu^3}\right).
	\end{equation}
\end{proposition}

\begin{proof}
	\emph{Step 1: removing the diagonal.} Since $Ew=w$ and $K=E(\hat P\otimes\hat P)E-uu^t$,
	\begin{equation}\label{eq:Estep}
		Kw = E\left(\hat P\otimes\hat P\right)w - u\left\langle u,w\right\rangle,
		\qquad\text{so}\qquad
		\Vert Kw\Vert \leq \left\Vert\left(\hat P\otimes\hat P\right)w\right\Vert
		+ \left|\left\langle u,w\right\rangle\right|,
	\end{equation}
	using $\Vert E\Vert\leq1$ and $\Vert u\Vert\leq1$. The operator $E$ does not commute
	with $\hat P\otimes\hat P$, but it is an orthogonal projection, and
	$\hat P\otimes\hat P$ is diagonal in $\{v_i\otimes v_j\}$.

	\emph{Step 2: the top component of $w$.} By~\eqref{eq:uwexact} and
	Lemma~\ref{lem:goodevent}, $\langle u,w\rangle=\vol(G)^{-1}-c^2$ with
	$|\vol(G)^{-1}|\asymp(n\mu)^{-1}$ and $c^2=O(n^{-2})=O((n\mu)^{-1})$, since
	$c=\sum_x\pi_x^2\leq\max_x\pi_x\leq C/n$, so
	\begin{equation}\label{eq:topcomp}
		\left|\left\langle u,w\right\rangle\right| = O\left(\frac{1}{n\mu}\right).
	\end{equation}
	The same computation with $\phi$ in place of $u$ gives
	$\langle\phi,w\rangle=\sqrt\pi^{\,t}W\sqrt\pi=\vol(G)^{-1}-c^2$ as well,
	by~\eqref{eq:uwexact} and $\sqrt\pi^{\,t}U\sqrt\pi=1-c$, so the top block of $w$
	satisfies $\Vert w_{\mathrm{top}}\Vert=O\left((n\mu)^{-1}\right)$ too. These are
	absolute bounds, not bounds relative to $\Vert w\Vert$.

	\emph{Step 3: the mixed component of $w$.} Put $q\defeq\pi^{3/2}$, that is
	$q_x=\pi_x^{3/2}$. From~\eqref{eq:wclosed} and $\hat P\sqrt\pi=\sqrt\pi$,
	\begin{equation}\label{eq:mixedrow}
		\sqrt\pi^{\,t}W = c\left(\sqrt\pi^{\,t}-q^t\right) - q^t\hat P
		+ \frac{1}{\vol(G)}\sqrt\pi^{\,t}
		= \left(c+\frac{1}{\vol(G)}\right)\sqrt\pi^{\,t} - c\,q^t - q^t\hat P,
	\end{equation}
	using $\sqrt\pi^{\,t}U=\sqrt\pi^{\,t}-q^t$ and
	$\sqrt\pi^{\,t}B=\sqrt\pi^{\,t}\hat P\Pi\hat P=q^t\hat P$. Decompose
	$q=\langle q,\sqrt\pi\rangle\sqrt\pi+q_\perp$. The first term
	of~\eqref{eq:mixedrow} is parallel to $\sqrt\pi$, and $\hat P$ preserves
	$\sqrt\pi^{\,\perp}$, so
	\begin{equation}
		\left\Vert\left(\sqrt\pi^{\,t}W\right)_\perp\right\Vert
		\leq \left(c+\lambda_\star\right)\Vert q_\perp\Vert.
	\end{equation}
	Now $q$ is nearly parallel to $\sqrt\pi$. On a regular graph $q=n^{-1}\sqrt\pi$
	and $q_\perp=0$. In general, let $\bar d=\vol(G)/n$ and
	$\varepsilon_x=d_x/\bar d-1$, so that $\pi_x-n^{-1}=\varepsilon_x/n$. Since $q_\perp$
	is the distance from $q$ to the line $\R\sqrt\pi$,
	\begin{equation*}
		\Vert q_\perp\Vert \leq \left\Vert q-n^{-1}\sqrt\pi\right\Vert
		= \left\Vert\left(\sqrt{\pi_x}\left(\pi_x-n^{-1}\right)\right)_{x\in V}\right\Vert
		\leq \frac1n\max_{x}\sqrt{\pi_x}\,\Vert\varepsilon\Vert.
	\end{equation*}
	The mean minimises the sum of squared deviations, so on $\cF_\nu\cap\mathcal V_n$
	\begin{equation*}
		\Vert\varepsilon\Vert^2 = \frac{1}{\bar d^2}\sum_x\left(d_x-\bar d\right)^2
		\leq \frac{1}{\bar d^2}\sum_xD_x^2 \leq \frac{2n\mu}{(1-\nu)^2\mu^2},
	\end{equation*}
	and $\max_x\pi_x\leq C/n$. Hence
	\begin{equation}\label{eq:qperp}
		\Vert q_\perp\Vert = O\left(\frac{1}{n\sqrt\mu}\right).
	\end{equation}
	For the probability in~\eqref{eq:Vevent}, write $v=p_n(1-p_n)$. By~\eqref{eq:Dsquares},
	$\sum_xD_x^2=2\sum_e\eta_e^2+2T_2$, so $\E\sum_xD_x^2=n(n-1)v\leq n\mu$. The variance
	of $\sum_e\eta_e^2$ is at most $\binom n2\E\eta_e^4\leq\binom n2v$, and
	$\Var(T_2)\leq n^3p_n^2/2$ by~\eqref{eq:LT2var}. Hence
	$\Var(\sum_xD_x^2)\leq8\Var(\sum_e\eta_e^2)+8\Var(T_2)\leq4n\mu+4n\mu^2$, and
	Chebyshev's inequality gives
	$\P(\mathcal V_n^c)\leq(4n\mu+4n\mu^2)/(n\mu)^2\leq8/n$, using $\mu\geq1$ for $n$ large.
	Since $c\leq C/n$ and
	$\lambda_\star\leq C\mu^{-1/2}$, the same bound holds for $W\sqrt\pi$ by symmetry of
	$W$, and therefore the mixed block of $w$ has norm
	\begin{equation}\label{eq:mixedcomp}
		\Vert w_{\mathrm{mix}}\Vert = O\left(\frac{c+\lambda_\star}{n\sqrt\mu}\right)
		= O\left(\frac{1}{n\mu}\right).
	\end{equation}

	\emph{Step 4: conclusion.} Decompose $w=w_{\mathrm{top}}+w_{\mathrm{mix}}
	+w_{\mathrm{bulk}}$ along the three blocks. Then
	\begin{equation}
		\left\Vert\left(\hat P\otimes\hat P\right)w\right\Vert
		\leq \underbrace{\Vert w_{\mathrm{top}}\Vert}_{O\left((n\mu)^{-1}\right)}
		+ \underbrace{\lambda_\star\Vert w_{\mathrm{mix}}\Vert}_{O\left((n\mu)^{-1}\right)}
		+ \underbrace{\lambda_\star^2\Vert w_{\mathrm{bulk}}\Vert}_{\leq C_\star^2\mu^{-1}\Vert w\Vert},
	\end{equation}
	which with~\eqref{eq:Estep} and~\eqref{eq:topcomp} gives~\eqref{eq:doublybulk}. For
	the consequence, $\Vert w\Vert^2=\Vert Ku\Vert^2=O(n^{-1}\mu^{-2})$ by
	Lemma~\ref{lem:deltabound}, so
	\begin{equation}\label{eq:Stailtwoterms}
		\Vert Kw\Vert\,\Vert w\Vert
		\leq \frac{C_\star^2}{\mu}\Vert w\Vert^2 + \frac{C\Vert w\Vert}{n\mu}
		= O\left(\frac{1}{n\mu^3}\right) + O\left(\frac{1}{n^{3/2}\mu^2}\right),
	\end{equation}
	and the second term is at most $\mu/\sqrt n\leq1$ times the first when
	$\mu\leq\sqrt n$, which gives~\eqref{eq:Stailsize}. Only the upper bound on
	$\Vert w\Vert$ has been used.
\end{proof}

\subsection{Concentration of the resolvent tail}\label{sec:tailconc}
The size bound of Proposition~\ref{prop:doublybulk} would give the central limit
theorem only for $\mu\gg n^{1/4}$ (Remark~\ref{rem:whyquarter}). We now bound the
fluctuation of $\Stail$ instead. By the Efron--Stein inequality it suffices to bound
the influence of a single edge. Three facts about operator norms are used. The proxy
$w=Ku$ has small operator norm because of an exact cancellation of rank-one terms
(Lemma~\ref{lem:Wop}). The bound persists under the resolvent, because the removal of the diagonal
costs a factor $1+O(\mu^{-1})$ per step while $\hat P\otimes\hat P$ contracts the
doubly-bulk block by $\lambda_\star^2=O(\mu^{-1})$ (Lemma~\ref{lem:opresolvent}). The
change of $w$ under a single edge toggle has bounded rank (Lemma~\ref{lem:winfluence}).
The three are combined by the H\"older inequality
\begin{equation}\label{eq:holder}
	\left|\left\langle X,Z\right\rangle_F\right| \leq \Vert X\Vert_*\Vert Z\Vert_{\mathrm{op}}
	\leq \sqrt{\operatorname{rank}X}\,\Vert X\Vert_F\Vert Z\Vert_{\mathrm{op}},
\end{equation}
$\Vert\cdot\Vert_*$ denoting the nuclear norm. The Cauchy--Schwarz inequality in place
of~\eqref{eq:holder} loses a factor $\sqrt n\,\mu$.

Throughout this subsection, for $v\in\ell^2(V\times V)$ we write
$\Vert v\Vert_{\mathrm{op}}$ for the operator norm of the matrix identified with $v$, so
that $\Vert v\Vert_{\mathrm{op}}\leq\Vert v\Vert$. We also adopt the convention
\begin{equation}\label{eq:Stailconvention}
	\Stail \defeq 0 \quad\text{on}\quad \left\{\Vert K\Vert\geq\tfrac12\right\},
\end{equation}
which makes $\Stail$ a bounded random variable defined for every realisation of
$G(n,p_n)$. Indeed $|\Stail|\leq\Vert K\Vert\Vert R_K\Vert\Vert w\Vert^2\leq1$ always,
since $\Vert w\Vert\leq\Vert K\Vert\Vert u\Vert\leq1$. The convention changes nothing on
$\cC_n$, where $\Vert K\Vert\leq\lambda_\star\leq C_\star\mu^{-1/2}<\tfrac12$ for $n$
large by Lemma~\ref{lem:deltabound}. Constants denoted $C$ depend only on $\nu$ and
$C_\star$ of Definition~\ref{def:goodevent} and may change from line to line.

We record once the matrix form of $K$. If $Z$ is symmetric with zero diagonal and
$z=\vek(Z)$, then $Ez=z$ and
\begin{equation}\label{eq:Kmatrixform}
	K z \ \longleftrightarrow\ \left(\hat PZ\hat P\right)^\circ
	- \left\langle U,Z\right\rangle_F\,U,
	\qquad
	\left\langle u,z\right\rangle = \left\langle U,Z\right\rangle_F = \sqrt\pi^{\,t}Z\sqrt\pi,
\end{equation}
the last equality because $Z$ has zero diagonal, so that the $-\Pi$ of
$U=\sqrt\pi\sqrt\pi^{\,t}-\Pi$ does not contribute.

\begin{lemma}[The proxy has small operator norm]\label{lem:Wop}
	With $M=\hat P-\sqrt\pi\sqrt\pi^{\,t}$ and $q=\pi^{3/2}$ as in
	Lemma~\ref{lem:Kuexact},
	\begin{equation}\label{eq:Wclosedform}
		W = -c\,\Pi + \frac{1}{\vol(G)}I - \sqrt\pi\left(Mq\right)^t
		- \left(Mq\right)\sqrt\pi^{\,t} - M\Pi M,
		\qquad
		W\sqrt\pi = \frac{\sqrt\pi}{\vol(G)} - c\,q - Mq,
	\end{equation}
	both exactly and with no good event. On $\cC_n$,
	\begin{equation}\label{eq:Wopbound}
		\Vert W\Vert_{\mathrm{op}} \leq \frac{C}{n\sqrt\mu},
		\qquad
		\Vert W\sqrt\pi\Vert \leq \frac{C}{n\sqrt\mu},
		\qquad
		\left|\left\langle u,w\right\rangle\right| \leq \frac{C}{n\mu}.
	\end{equation}
\end{lemma}

\begin{proof}
	Substituting the splitting~\eqref{eq:Bsplit} of $B$ into $W=cU-B^\circ$
	of~\eqref{eq:wclosed} and using $U=\sqrt\pi\sqrt\pi^{\,t}-\Pi$ and
	$B^\circ=B-\vol(G)^{-1}I$, the two contributions $c\sqrt\pi\sqrt\pi^{\,t}$ cancel and
	the first identity of~\eqref{eq:Wclosedform} follows. For the second, $M\sqrt\pi=0$
	makes the last two terms vanish, and $(Mq)^t\sqrt\pi=q^tM\sqrt\pi=0$ the third, while
	$\Pi\sqrt\pi=q$.

	The cancellation is needed: $\Vert cU\Vert_{\mathrm{op}}$ and
	$\Vert B^\circ\Vert_{\mathrm{op}}$ are each of order $n^{-1}$ on $\cC_n$.

	On $\cC_n$ Lemma~\ref{lem:goodevent} gives $\pi_{\max}\leq Cn^{-1}$,
	$\vol(G)\geq n\mu/C$, $\Vert q\Vert^2=\sum_x\pi_x^3\leq Cn^{-2}$ and
	$\lambda_\star\leq C_\star\mu^{-1/2}$. Hence, term by term
	in~\eqref{eq:Wclosedform},
	\begin{equation}
		\left\Vert-c\Pi+\frac{I}{\vol(G)}\right\Vert_{\mathrm{op}}
		\leq c\,\pi_{\max}+\frac{1}{\vol(G)} \leq \frac{C}{n\mu},
		\qquad
		\left\Vert\sqrt\pi\left(Mq\right)^t\right\Vert_{\mathrm{op}}
		= \Vert Mq\Vert \leq \lambda_\star\Vert q\Vert \leq \frac{C}{n\sqrt\mu},
	\end{equation}
	using $\Vert\sqrt\pi\Vert=1$, and
	$\Vert M\Pi M\Vert_{\mathrm{op}}\leq\lambda_\star^2\pi_{\max}\leq C(n\mu)^{-1}$. This
	is the first bound of~\eqref{eq:Wopbound}, and the same three estimates applied to
	$W\sqrt\pi$ give the second. The third is~\eqref{eq:uwexact} together
	with~\eqref{eq:goodeventscales}.
\end{proof}

A contraction in Frobenius norm does not bound operator norms, and iterating
$\Vert Kz\Vert_{\mathrm{op}}\leq(1+O(\mu^{-1}))\Vert z\Vert_{\mathrm{op}}$ diverges. In
the next lemma the loss $O(\mu^{-1})$ from removing the diagonal is compensated by the
contraction $\lambda_\star^2=O(\mu^{-1})$ on the doubly-bulk block, as in
Proposition~\ref{prop:doublybulk}. The top and mixed blocks are tracked by two scalars,
and the resulting three-term recursion contracts.

\begin{lemma}[Operator-norm stability under the resolvent]\label{lem:opresolvent}
	On $\cC_n$, for $n$ large enough,
	\begin{equation}\label{eq:RKwop}
		\left\Vert R_Kw\right\Vert_{\mathrm{op}} \leq \frac{C}{n\sqrt\mu},
		\qquad
		\left\Vert R_Kw\right\Vert \leq 2\Vert w\Vert \leq \frac{C}{\sqrt n\,\mu},
		\qquad
		\left|\left\langle u,R_Kw\right\rangle\right| \leq \frac{C}{n\mu}.
	\end{equation}
\end{lemma}

\begin{proof}
	Write $w_k\defeq K^kw$ and let $W_k$ be its matrix, so $W_0=W$, and set
	\begin{equation}
		\beta_k \defeq \Vert W_k\Vert_{\mathrm{op}},
		\qquad
		\rho_k \defeq \Vert W_k\sqrt\pi\Vert,
		\qquad
		\tau_k \defeq \left|\left\langle u,w_k\right\rangle\right|.
	\end{equation}
	All three are finite and $\beta_k,\rho_k\leq\Vert w_k\Vert\leq\lambda_\star^k\Vert w\Vert$
	by Lemma~\ref{lem:deltabound}, so the three series below converge absolutely; we
	abbreviate $\Sigma_\beta\defeq\sum_{k\geq0}\beta_k$, $\Sigma_\rho\defeq\sum_{k\geq0}\rho_k$
	and $\Sigma_\tau\defeq\sum_{k\geq0}\tau_k$. Since $R_Kw=\sum_{k\geq0}w_k$, the first assertion
	of~\eqref{eq:RKwop} will follow from $\Sigma_\beta\leq C(n\sqrt\mu)^{-1}$.

	\emph{Step 1: the scalars $\tau_k$.} By~\eqref{eq:Kmatrixform},
	$\tau_k=|\sqrt\pi^{\,t}W_k\sqrt\pi|$. Since $K$ is symmetric and $w=Ku$, for $k\geq1$
	we have $\langle u,K^kw\rangle=\langle Ku,K^{k-1}Ku\rangle=\langle w,K^{k-1}w\rangle$,
	whence $\tau_k\leq\lambda_\star^{k-1}\Vert w\Vert^2$, while
	$\tau_0=|\langle u,w\rangle|\leq C(n\mu)^{-1}$ by~\eqref{eq:Wopbound}. With
	$\Vert w\Vert^2=O(n^{-1}\mu^{-2})$ from Lemma~\ref{lem:deltabound} and
	$\lambda_\star\leq\tfrac12$,
	\begin{equation}\label{eq:Tbound}
		\Sigma_\tau \leq \frac{C}{n\mu} + \frac{\Vert w\Vert^2}{1-\lambda_\star} \leq \frac{C}{n\mu}.
	\end{equation}

	\emph{Step 2: the recursion.} Each $W_k$ is symmetric with zero diagonal, by
	induction on $k$: $W_0=W$ is by~\eqref{eq:wclosed}, and the recursion below preserves
	both properties. Fix $k$ and abbreviate $Z\defeq W_k$, so that
	$W_{k+1}=(\hat PZ\hat P)^\circ-\tau_k^\pm U$ with $\tau^\pm_k=\langle U,Z\rangle_F$
	by~\eqref{eq:Kmatrixform}. Insert $\hat P=\sqrt\pi\sqrt\pi^{\,t}+M$ on both sides:
	\begin{equation}\label{eq:PZPsplit}
		\hat PZ\hat P
		= \left(\sqrt\pi^{\,t}Z\sqrt\pi\right)\sqrt\pi\sqrt\pi^{\,t}
		+ \sqrt\pi\left(MZ\sqrt\pi\right)^t + \left(MZ\sqrt\pi\right)\sqrt\pi^{\,t}
		+ MZM,
	\end{equation}
	using the symmetry of $Z$ and of $M$. Taking operator norms and using
	$\Vert M\Vert_{\mathrm{op}}=\lambda_\star$,
	\begin{equation}
		\left\Vert\hat PZ\hat P\right\Vert_{\mathrm{op}}
		\leq \tau_k + 2\lambda_\star\rho_k + \lambda_\star^2\beta_k.
	\end{equation}
	For the removed diagonal, $(\hat PZ\hat P)_{xx}=(\hat Pe_x)^tZ(\hat Pe_x)$ and
	\begin{equation}\label{eq:Pcolumn}
		\left\Vert\hat Pe_x\right\Vert^2 = \sum_{y\sim x}\frac{1}{d_xd_y}
		\leq \frac{1}{d_{\min}} \leq \frac{1}{(1-\nu)\mu}
		\qquad\text{on }\cC_n,
	\end{equation}
	so that
	$\Vert\diag(\hat PZ\hat P)\Vert_{\mathrm{op}}=\max_x|(\hat PZ\hat P)_{xx}|
	\leq\beta_k/((1-\nu)\mu)$. Finally $\Vert U\Vert_{\mathrm{op}}\leq1+\pi_{\max}\leq2$.
	Collecting, and writing $a\defeq\lambda_\star^2+((1-\nu)\mu)^{-1}$,
	\begin{equation}\label{eq:betarec}
		\beta_{k+1} \leq a\,\beta_k + 2\lambda_\star\rho_k + 3\tau_k .
	\end{equation}

	For $\rho$, multiply the same decomposition by $\sqrt\pi$ on the right. From
	$\hat P\sqrt\pi=\sqrt\pi$ we get $\hat PZ\hat P\sqrt\pi=\hat P(Z\sqrt\pi)$; splitting
	$Z\sqrt\pi=(\sqrt\pi^{\,t}Z\sqrt\pi)\sqrt\pi+z_\perp$ with $z_\perp\perp\sqrt\pi$ and
	$\Vert z_\perp\Vert\leq\rho_k$, and using that $\hat P$ preserves
	$\sqrt\pi^{\,\perp}$ with norm $\lambda_\star$ there,
	$\Vert\hat PZ\hat P\sqrt\pi\Vert\leq\tau_k+\lambda_\star\rho_k$. Next
	$\Vert\diag(\hat PZ\hat P)\sqrt\pi\Vert^2=\sum_x\pi_x(\hat PZ\hat P)_{xx}^2
	\leq(\beta_k/((1-\nu)\mu))^2$ by~\eqref{eq:Pcolumn} and $\sum_x\pi_x=1$, and
	$\Vert U\sqrt\pi\Vert=\Vert\sqrt\pi-q\Vert\leq2$. Hence, with
	$b\defeq((1-\nu)\mu)^{-1}$,
	\begin{equation}\label{eq:rhorec}
		\rho_{k+1} \leq b\,\beta_k + \lambda_\star\rho_k + 3\tau_k .
	\end{equation}

	\emph{Step 3: summation.} On $\cC_n$ we have $a\leq\alpha/\mu$ and $b\leq\alpha/\mu$
	with $\alpha\defeq C_\star^2+(1-\nu)^{-1}$, and $\lambda_\star\leq C_\star\mu^{-1/2}$;
	take $n$ large enough that $\lambda_\star\leq\tfrac12$ and
	$a+4\lambda_\star b\leq\tfrac12$. Summing~\eqref{eq:rhorec} over $k\geq0$,
	\begin{equation}
		\Sigma_\rho - \rho_0 \leq b\,\Sigma_\beta + \lambda_\star\Sigma_\rho + 3\Sigma_\tau,
		\qquad\text{so}\qquad
		\Sigma_\rho \leq 2\left(\rho_0 + b\,\Sigma_\beta + 3\Sigma_\tau\right),
	\end{equation}
	and summing~\eqref{eq:betarec} and substituting,
	\begin{equation}
		\Sigma_\beta\left(1 - a - 4\lambda_\star b\right)
		\leq \beta_0 + 4\lambda_\star\rho_0 + \left(12\lambda_\star+3\right)\Sigma_\tau,
		\qquad\text{so}\qquad
		\Sigma_\beta \leq 2\beta_0 + 8\lambda_\star\rho_0 + 18\,\Sigma_\tau.
	\end{equation}
	By Lemma~\ref{lem:Wop}, $\beta_0,\rho_0\leq C(n\sqrt\mu)^{-1}$, and $\Sigma_\tau\leq C(n\mu)^{-1}$
	by~\eqref{eq:Tbound}, which gives $\Sigma_\beta\leq C(n\sqrt\mu)^{-1}$ and the first
	bound of~\eqref{eq:RKwop}.

	The second is $\Vert R_K\Vert\leq(1-\lambda_\star)^{-1}\leq2$ from
	Lemma~\ref{lem:deltabound} together with $\Vert w\Vert^2=O(n^{-1}\mu^{-2})$, and the
	third is $|\langle u,R_Kw\rangle|\leq \Sigma_\tau\leq C(n\mu)^{-1}$.
\end{proof}

We now turn to the effect of a single edge. Fix a pair $e=\{a,b\}$ of distinct vertices
and let $G^{(e)}$ be the graph obtained from $G$ by toggling it, so that with
$\epsilon\defeq1-2A_{ab}\in\{-1,1\}$,
\begin{equation}\label{eq:toggle}
	A' = A + \epsilon\left(e_ae_b^t+e_be_a^t\right).
\end{equation}
All quantities attached to $G^{(e)}$ carry a prime, and $\Delta X\defeq X'-X$ for any of
them; $\Delta_e$ acting on a scalar functional of the graph means the same thing.
Throughout, $\Xi\defeq\Delta\hat P$. We always assume both $G\in\cC_n$ and
$G^{(e)}\in\cC_n$, since the Efron--Stein bound below uses the influence only on this
event. Here $\cC_n^{(e)}$ denotes the event $\cC_n$ evaluated at $G^{(e)}$.

\begin{lemma}[One-edge influence of the proxy]\label{lem:winfluence}
	Suppose $G,G^{(e)}\in\cC_n$ and let $\widehat W\defeq c\,\sqrt\pi\sqrt\pi^{\,t}-B$, so
	that $W=\widehat W-\diag(\widehat W)$. Then
	\begin{equation}\label{eq:Xidecomp}
		\operatorname{rank}\Xi \leq 6,
		\qquad
		\Vert\Xi\Vert_F \leq \frac{C}{\mu},
	\end{equation}
	and there are a matrix $X_e$ and a scalar $\theta_e$ with
	\begin{equation}\label{eq:Wsplit}
		\Delta\widehat W = X_e + \theta_e\widehat W,
		\qquad
		\operatorname{rank}X_e \leq 12,
		\qquad
		\Vert X_e\Vert_F \leq \frac{C}{n\mu^{3/2}},
		\qquad
		\left|\theta_e\right| \leq \frac{C}{n\mu}.
	\end{equation}
	Consequently
	\begin{equation}\label{eq:Deltawu}
		\Vert\Delta w\Vert \leq \frac{C}{n\mu^{3/2}},
		\qquad
		\Vert\Delta u\Vert \leq \frac{C}{\sqrt n\,\mu}.
	\end{equation}
\end{lemma}

The proof is a direct computation and is in Appendix~\ref{sec:appendixproofs}.

\begin{proposition}[Per-edge influence of the tail]\label{prop:tailinfluence}
	There is a constant $C$ such that, for $n$ large enough and for every pair
	$e=\{a,b\}$ with $G\in\cC_n$ and $G^{(e)}\in\cC_n$,
	\begin{equation}\label{eq:tailinfluence}
		\left|\Delta_e\Stail\right| \leq \frac{C}{n^2\mu^2}.
	\end{equation}
\end{proposition}

\begin{proof}
	Write $J\defeq KR_K=R_K-I$, which is symmetric, and likewise $J'$. Adding and
	subtracting $\langle w,J'w\rangle$ and using the resolvent identity
	$R_{K'}-R_K=R_{K'}(K'-K)R_K$,
	\begin{equation}\label{eq:twochannel}
		\Delta_e\Stail
		= \underbrace{\left\langle\Delta w,\,J'\left(w+w'\right)\right\rangle}_{\text{channel }1}
		+ \underbrace{\left\langle w,\,R_{K'}\left(\Delta K\right)R_Kw\right\rangle}_{\text{channel }2},
	\end{equation}
	an identity with no discarded remainder. Set $Y\defeq R_Kw$ and $Y'\defeq R_{K'}w$,
	and let $\mathcal Y,\mathcal Y'$ be their matrices. By Lemma~\ref{lem:opresolvent} applied to $G$
	and to $G^{(e)}$, together with $\Vert R_{K'}(w-w')\Vert_{\mathrm{op}}
	\leq\Vert R_{K'}\Vert\Vert\Delta w\Vert\leq C n^{-1}\mu^{-3/2}$
	and~\eqref{eq:Deltawu},
	\begin{equation}\label{eq:Yops}
		\Vert\mathcal Y\Vert_{\mathrm{op}},\ \Vert\mathcal Y'\Vert_{\mathrm{op}} \leq \frac{C}{n\sqrt\mu},
		\qquad
		\Vert\mathcal Y\Vert_F,\ \Vert\mathcal Y'\Vert_F \leq \frac{C}{\sqrt n\,\mu},
		\qquad
		\left|\left\langle u,Y\right\rangle\right|,\ \left|\left\langle u,Y'\right\rangle\right|
		\leq \frac{C}{n\mu},
	\end{equation}
	the last for $Y'$ because
	$\langle u,Y'\rangle=\langle u',R_{K'}w'\rangle-\langle\Delta u,R_{K'}w'\rangle
	+\langle u,R_{K'}(w-w')\rangle$ and the last two terms are at most
	$Cn^{-1}\mu^{-2}$ and $Cn^{-1}\mu^{-3/2}$ by~\eqref{eq:Deltawu}.

	\emph{Channel 1.} Let $Z$ be the matrix of $J'(w+w')$. It has zero diagonal, because
	$K'$ and hence $J'$ map into the range of $E$ and $E(w+w')=w+w'$. Therefore
	$\langle\diag(\Delta\widehat W),Z\rangle_F=0$ and, by Lemma~\ref{lem:winfluence},
	\begin{equation}
		\left\langle\Delta w,J'\left(w+w'\right)\right\rangle
		= \left\langle\Delta\widehat W,Z\right\rangle_F
		= \left\langle X_e,Z\right\rangle_F + \theta_e\left\langle W,Z\right\rangle_F .
	\end{equation}
	Now $J'(w+w')=R_{K'}(w+w')-(w+w')$, so $\Vert Z\Vert_{\mathrm{op}}\leq
	\Vert\mathcal Y'\Vert_{\mathrm{op}}+\Vert R_{K'}w'\Vert_{\mathrm{op}}
	+\Vert W\Vert_{\mathrm{op}}+\Vert W'\Vert_{\mathrm{op}}\leq C(n\sqrt\mu)^{-1}$
	by~\eqref{eq:Yops} and Lemma~\ref{lem:Wop}, and~\eqref{eq:holder}
	with $\operatorname{rank}X_e\leq12$ gives
	\begin{equation}
		\left|\left\langle X_e,Z\right\rangle_F\right|
		\leq \sqrt{12}\,\Vert X_e\Vert_F\Vert Z\Vert_{\mathrm{op}}
		\leq \sqrt{12}\cdot\frac{C}{n\mu^{3/2}}\cdot\frac{C}{n\sqrt\mu}
		\leq \frac{C}{n^2\mu^2}.
	\end{equation}
	For the second piece, $\Vert J'v\Vert=\Vert K'R_{K'}v\Vert\leq2\lambda_\star'\Vert v\Vert$,
	so by the Cauchy--Schwarz inequality, which suffices here because of the factor
	$\theta_e$,
	\begin{equation}
		\left|\theta_e\left\langle W,Z\right\rangle_F\right|
		\leq \frac{C}{n\mu}\cdot\Vert w\Vert\cdot2\lambda_\star'\left(\Vert w\Vert+\Vert w'\Vert\right)
		\leq \frac{C}{n\mu}\cdot\frac{1}{\sqrt\mu}\cdot\frac{C}{n\mu^2}
		= \frac{C}{n^2\mu^{7/2}}.
	\end{equation}

	\emph{Channel 2.} Since $R_{K'}$ is symmetric, channel 2 equals
	$\langle Y',(\Delta K)Y\rangle$, and by~\eqref{eq:Kdef}
	\begin{equation}
		\Delta K
		= E\left(\hat P'\otimes\hat P'-\hat P\otimes\hat P\right)E
		- \left(u'u'^t-uu^t\right).
	\end{equation}
	For the first part, $EY=Y$ and $EY'=Y'$, and in matrix form
	$\hat P'\mathcal Y\hat P'-\hat P\mathcal Y\hat P=\Xi\mathcal Y\hat P'+\hat P\mathcal Y\Xi$ exactly, so that
	\begin{equation}
		\left\langle Y',E\left(\hat P'\otimes\hat P'-\hat P\otimes\hat P\right)EY\right\rangle
		= \tr\left(\Xi\,\mathcal Y\hat P'\mathcal Y'\right)
		+ \tr\left(\Xi\,\mathcal Y'\hat P\mathcal Y\right),
	\end{equation}
	using the symmetry of $\mathcal Y,\mathcal Y'$ and the cyclicity of the trace. Both traces are
	handled by~\eqref{eq:holder} with $\operatorname{rank}\Xi\leq6$: since
	$\Vert\hat P\Vert_{\mathrm{op}}=\Vert\hat P'\Vert_{\mathrm{op}}=1$,
	\begin{equation}
		\left|\tr\left(\Xi\,\mathcal Y\hat P'\mathcal Y'\right)\right|
		\leq \sqrt6\,\Vert\Xi\Vert_F\Vert\mathcal Y\Vert_{\mathrm{op}}\Vert\mathcal Y'\Vert_{\mathrm{op}}
		\leq \sqrt6\cdot\frac{C}{\mu}\cdot\frac{C}{n\sqrt\mu}\cdot\frac{C}{n\sqrt\mu}
		= \frac{C}{n^2\mu^2},
	\end{equation}
	and the same for the other. This is the term that sets the size
	of~\eqref{eq:tailinfluence}. For the rank-one part, write
	$u'u'^t-uu^t=(\Delta u)u'^t+u(\Delta u)^t$, so that its contribution is
	\begin{equation}
		-\left\langle Y',\Delta u\right\rangle\left\langle u',Y\right\rangle
		- \left\langle Y',u\right\rangle\left\langle\Delta u,Y\right\rangle,
	\end{equation}
	whose two summands are at most
	$\Vert\Delta u\Vert\Vert Y'\Vert\cdot(|\langle u,Y\rangle|+\Vert\Delta u\Vert\Vert Y\Vert)$
	and $|\langle u,Y'\rangle|\cdot\Vert\Delta u\Vert\Vert Y\Vert$, hence at most
	$C(n\mu^2)^{-1}\cdot C(n\mu)^{-1}=C n^{-2}\mu^{-3}$ by~\eqref{eq:Yops}
	and~\eqref{eq:Deltawu}. Collecting the four estimates gives~\eqref{eq:tailinfluence}.
\end{proof}

\begin{theorem}[Concentration of the resolvent tail]\label{thm:tailconcentration}
	Let $\mu\gg\log n$. Then, with the convention~\eqref{eq:Stailconvention},
	\begin{equation}\label{eq:tailsd}
		\mathrm{sd}\left(\Stail\right) = O\left(\frac{1}{n^{3/2}\mu^{3/2}}\right)
		= o\left(\frac{1}{n^{3/2}\mu}\right).
	\end{equation}
\end{theorem}

\begin{proof}
	We apply the Efron--Stein inequality~\cite[Thm.~3.1]{boucheron2013concentration} over
	the $\binom n2$ independent edge indicators. Let $\Stail^{(e)}$ denote the value of
	$\Stail$ after resampling the indicator of the pair $e$, so that
	\begin{equation}\label{eq:EStail}
		\Var\left(\Stail\right) \leq \frac12\sum_{e}
		\E\left[\left(\Stail-\Stail^{(e)}\right)^2\right].
	\end{equation}
	Split each summand according to whether both graphs lie in $\cC_n$. With $\mathcal T_e$ as in the proof of
	Lemma~\ref{lem:proxyconcentration}, Proposition~\ref{prop:tailinfluence} gives the
	pointwise bound
	$(\Stail-\Stail^{(e)})^2\I_{\cC_n\cap\cC_n^{(e)}}\leq\I_{\mathcal T_e}C^2/(n^4\mu^4)$.
	Taking expectations,
	\begin{equation}
		\E\left[\left(\Stail-\Stail^{(e)}\right)^2
		\I_{\cC_n\cap\cC_n^{(e)}}\right] \leq 2p_n\cdot\frac{C^2}{n^4\mu^4}.
	\end{equation}
	Off that event we use the deterministic bound $|\Stail|\leq1$
	of~\eqref{eq:Stailconvention}, which gives
	$\E[(\Stail-\Stail^{(e)})^2\I_{(\cC_n\cap\cC_n^{(e)})^c}]
	\leq4\,\P((\cC_n\cap\cC_n^{(e)})^c)\leq8\,\P(\cC_n^c)$, the last step because
	resampling one indicator preserves the law of the graph. Since $\mu\gg\log n$,
	Lemma~\ref{lem:goodevent} makes $\P(\cC_n^c)=O(n^{-k})$ for every $k$; taking $k=10$
	and summing~\eqref{eq:EStail} over the $\binom n2\leq n^2/2$ pairs,
	\begin{equation}
		\Var\left(\Stail\right)
		\leq \frac{n^2}{2}\left(\frac{2p_nC^2}{n^4\mu^4}+O\left(n^{-10}\right)\right)
		\leq \frac{C^2}{n^3\mu^3} + O\left(n^{-8}\right)
		= O\left(\frac{1}{n^3\mu^3}\right),
	\end{equation}
	using $n^2p_n=n\mu$ and, for the last step, $\mu\leq n$, so that
	$n^{-3}\mu^{-3}\geq n^{-6}$. Taking square roots gives the first equality
	of~\eqref{eq:tailsd}, and the second is $\mu\to\infty$.
\end{proof}

\begin{remark}[Hypotheses used]\label{rem:tailmechanism}
	Every estimate above is deterministic on $\cC_n$, and Lemma~\ref{lem:opresolvent}
	needs only $\lambda_\star=O(\mu^{-1/2})$ and $d_x\asymp\mu$. The condition
	$\limsup p_n<1$ is not used in this subsection.
\end{remark}

\subsection{The higher powers of \texorpdfstring{$\rho$}{rho}}
Term 3 has size $n/\mu^2$, so a bound on its size does not suffice for $\mu\ll\sqrt n$.
Its fluctuation is small because it is a smooth function of $S_1$, $S_2$ and $\delta$
whose derivatives are small. Put
\begin{equation}\label{eq:deltatilde}
	\widetilde\delta \defeq \Vert Ku\Vert^2 + \Stail,
\end{equation}
with the convention~\eqref{eq:Stailconvention}. This is defined for every realisation,
and $\widetilde\delta=\delta$ on $\cC_n$ for $n$ large.

\begin{lemma}[Fluctuation of the higher powers]\label{lem:term3}
	Let $\mu\gg\log n$ and $\limsup p_n<1$. On $\cC_n$, let
	$F\defeq\Vert\pi\Vert_2^{-2}\sum_{k\geq2}\rho^k$ be term 3
	of~\eqref{eq:tmeetthreeterms}; set $F\defeq0$ on $\cC_n^c$. Then
	\begin{equation}\label{eq:term3fluct}
		\mathrm{sd}\left(F\,\I_{\cC_n}\right)
		= O\left(\frac{\sqrt n}{\mu^{5/2}}\right) + o\left(\frac{\sqrt n}{\mu^2}\right)
		= o\left(\sigma_n\right).
	\end{equation}
\end{lemma}

\begin{proof}
	Write $g(r)\defeq r^2/(1-r)$. By~\eqref{eq:IPRasratio}, $\Vert\pi\Vert_2^2=S_2/S_1^2$
	and $\vol(G)=S_1$, so $F=\Phi(S_1,S_2,\delta)$ with
	\begin{equation}
		\Phi(s_1,s_2,t) \defeq \frac{s_1^2}{s_2}\,g\big(r(s_1,s_2,t)\big),
		\qquad
		r(s_1,s_2,t) \defeq \frac{s_1}{s_2} - \frac{s_2}{s_1^2} + \frac{s_1^2}{s_2}\,t .
	\end{equation}
	Let $\mathcal B$ be the box of points with
	$s_1\in[(1-\nu)n\mu,(1+\nu)n\mu]$, $s_2\in[(1-\nu)^2n\mu^2,(1+\nu)^2n\mu^2]$ and
	$|t|\leq 2C_\delta n^{-1}\mu^{-2}$, where $C_\delta$ is the constant
	of~\eqref{eq:deltasize}. On $\cC_n$ the point $(S_1,S_2,\delta)$ lies in $\mathcal B$.
	So does $z_0\defeq(\E S_1,\E S_2,\E\widetilde\delta)$ for $n$ large, by
	Lemma~\ref{lem:degreemoments}, by~\eqref{eq:deltasize}, by $|\widetilde\delta|\leq2$
	and by $\P(\cC_n^c)=O(n^{-k})$.

	On $\mathcal B$ we have $s_1^2/s_2\asymp n$ and $|r|\leq C\mu^{-1}\leq\frac12$, hence
	$g(r)\leq C\mu^{-2}$ and $|g'(r)|\leq10|r|\leq C\mu^{-1}$. The partial derivatives of
	$r$ satisfy
	\begin{equation}
		\left|\partial_{s_1}r\right| \leq \frac{1}{s_2}+\frac{2s_2}{s_1^3}
		+\frac{2s_1|t|}{s_2} \leq \frac{C}{n\mu^2},
		\qquad
		\left|\partial_{s_2}r\right| \leq \frac{s_1}{s_2^2}+\frac{1}{s_1^2}
		+\frac{s_1^2|t|}{s_2^2} \leq \frac{C}{n\mu^3},
		\qquad
		\partial_tr = \frac{s_1^2}{s_2},
	\end{equation}
	using $\mu\leq n$ for the term $s_1^{-2}$. Hence on $\mathcal B$
	\begin{equation}
		\left|\partial_{s_1}\Phi\right| \leq \frac{2s_1}{s_2}g + \frac{s_1^2}{s_2}|g'|\left|\partial_{s_1}r\right|
		\leq \frac{C}{\mu^3},
		\qquad
		\left|\partial_{s_2}\Phi\right| \leq \frac{s_1^2}{s_2^2}g + \frac{s_1^2}{s_2}|g'|\left|\partial_{s_2}r\right|
		\leq \frac{C}{\mu^4},
		\qquad
		\left|\partial_t\Phi\right| = \frac{s_1^4}{s_2^2}|g'| \leq \frac{Cn^2}{\mu}.
	\end{equation}
	The box is convex, so the mean value theorem gives on $\cC_n$
	\begin{equation}
		\left|F-\Phi(z_0)\right| \leq \frac{C}{\mu^3}\left|S_1-\E S_1\right|
		+ \frac{C}{\mu^4}\left|S_2-\E S_2\right|
		+ \frac{Cn^2}{\mu}\left|\widetilde\delta-\E\widetilde\delta\right|.
	\end{equation}
	Since the variance is at most the mean square distance to any constant,
	\begin{equation}
		\Var\left(F\,\I_{\cC_n}\right)
		\leq \E\left[\left(F-\Phi(z_0)\right)^2\I_{\cC_n}\right] + \Phi(z_0)^2\,\P\left(\cC_n^c\right).
	\end{equation}
	The last term is $O(n^2\mu^{-4}n^{-k})$. By Lemma~\ref{lem:degreemoments},
	$\Var(S_1)=O(n\mu)$ and $\Var(S_2)=O(n\mu^3)$. By
	Lemma~\ref{lem:proxyconcentration} and Theorem~\ref{thm:tailconcentration},
	$\mathrm{sd}(\widetilde\delta)=o(n^{-3/2}\mu^{-1})$. Hence
	\begin{equation}
		\mathrm{sd}\left(F\,\I_{\cC_n}\right)
		\leq \frac{C\sqrt{n\mu}}{\mu^3} + \frac{C\sqrt{n\mu^3}}{\mu^4}
		+ \frac{Cn^2}{\mu}\cdot o\left(\frac{1}{n^{3/2}\mu}\right)
		+ O\left(\frac{n^{1-k/2}}{\mu^2}\right),
	\end{equation}
	which is~\eqref{eq:term3fluct}.
\end{proof}

\subsection{Proof of Theorem~A}

\begin{proof}[Proof of \namedthmref{A}]
	Since $\mu\gg\log n$, Lemma~\ref{lem:goodevent} places us on $\cC_n$ up to an event of probability
	$O(n^{-k})$, on which $\lambda_\star\leq C_\star\mu^{-1/2}<1$, so
	Proposition~\ref{prop:shermanmorrison} applies and~\eqref{eq:tmeetthreeterms} holds.

	We first make the restriction to $\cC_n$ explicit. By Lemma~\ref{lem:polybounds},
	$|t^\pi_{\mathrm{meet}}|\leq n^6$ and $\IPR\leq n$ on every graph. By the same lemma,
	$|H|\leq n^2$, $\Vert\pi\Vert_2^{-4}\leq n^2$, $|\widetilde\delta|\leq2$ and
	$|\Stail|\leq1$ on every graph, and $|F|\leq n$ for $n$ large since $F$ vanishes
	off $\cC_n$ and $|\rho|=O(\mu^{-1})$ on $\cC_n$, with the conventions of
	Section~\ref{sec:preliminaries}, \eqref{eq:Stailconvention}
	and~\eqref{eq:deltatilde}. By~\eqref{eq:badeventnegligible} it therefore suffices to
	prove the theorem for $t^\pi_{\mathrm{meet}}\I_{\cC_n}$, and every summand
	of~\eqref{eq:tmeetthreeterms} may be replaced by itself times $\I_{\cC_n}$, or by
	its untruncated version, at a cost of $O(n^{-k})$ in $L^2$ after centring. On
	$\cC_n$ we have $\widetilde\delta=\delta$. Below we use these replacements without
	further mention.

	By Lemma~\ref{lem:degreechannels} and Lemma~\ref{lem:term3}, $H$ and term 3
	of~\eqref{eq:tmeetthreeterms} have centred versions that are $o_\P(\sigma_n)$. Term 2 splits by~\eqref{eq:Stail} as
	\begin{equation}
		\frac{\delta}{\Vert\pi\Vert_2^4}
		= \frac{\Vert Ku\Vert^2}{\Vert\pi\Vert_2^4} + \frac{\Stail}{\Vert\pi\Vert_2^4},
	\end{equation}
	and the first summand has centred version $o_\P(\sigma_n)$ by
	Lemma~\ref{lem:proxyconcentration}. For the second we use
	Theorem~\ref{thm:tailconcentration} rather than the size of $\Stail$. Only a crude
	bound on $\E|\Stail|$ is needed. On $\cC_n$, $\Vert Kw\Vert\leq\lambda_\star\Vert w\Vert$
	and $1-\lambda_\star\geq\frac12$, so by~\eqref{eq:Stail} and
	Lemma~\ref{lem:deltabound}
	\begin{equation*}
		\left|\Stail\right| \leq 2\lambda_\star\Vert w\Vert^2
		= O\left(\frac{1}{n\mu^{5/2}}\right).
	\end{equation*}
	Since $|\Stail|\leq1$ always by~\eqref{eq:Stailconvention} and
	$\P(\cC_n^c)=O(n^{-k})$, also $\E|\Stail|=O(n^{-1}\mu^{-5/2})$. Since $\Stail$ may be
negative, we use this through $|\E\Stail|\leq\E|\Stail|$ in~\eqref{eq:productsd}.
	Apply~\eqref{eq:productsd} with $X=\Vert\pi\Vert_2^{-4}\leq n^2$ and $Y=\Stail$,
	together with~\eqref{eq:sdIPRsquared}:
	\begin{equation}\label{eq:Stailtransfer}
		\underbrace{n^2\cdot\mathrm{sd}\left(\Stail\right)}
		_{O\left(n^2\cdot n^{-3/2}\mu^{-3/2}\right)\ =\ O(\sigma_n/\sqrt\mu)}
		\ +\ \underbrace{\E\left|\Stail\right|\cdot\mathrm{sd}\left(\Vert\pi\Vert_2^{-4}\right)}
		_{O\left(n^{-1}\mu^{-5/2}\cdot n^{3/2}\mu^{-1/2}\right)\ =\ O(\sigma_n/\mu^2)}
		\ =\ o\left(\sigma_n\right),
	\end{equation}
	and Chebyshev's inequality gives that the centred version of
	$\Stail/\Vert\pi\Vert_2^4$ is $o_\P(\sigma_n)$. Collecting,
	\begin{equation}
		t^\pi_{\mathrm{meet}} - \E\left(t^\pi_{\mathrm{meet}}\right)
		= \IPR - \E\left(\IPR\right) + o_\P\left(\sigma_n\right),
	\end{equation}
	and \namedthmref{B} together with Slutsky's theorem gives the first display of
	\namedthmref{A}. The second display is the first divided by $n$, using
	$\sigma_n/n=\sqrt2(1-p_n)/(\mu\sqrt n)$.
\end{proof}

\begin{remark}[The role of Theorem~\ref{thm:tailconcentration}]\label{rem:whyquarter}
	The bound $|\Stail|=O(n^{-1}\mu^{-3})$ of Proposition~\ref{prop:doublybulk} would give
	\begin{equation}\label{eq:whatisneeded}
		\frac{1}{\sigma_n}\cdot\frac{\left|\Stail\right|}{\Vert\pi\Vert_2^4}
		= O\left(\frac{\mu}{\sqrt n}\cdot\frac{n^2}{n\mu^3}\right)
		= O\left(\frac{\sqrt n}{\mu^2}\right),
	\end{equation}
	which is $o(1)$ only when $\mu\gg n^{1/4}$. Theorem~\ref{thm:tailconcentration}
	closes the gap $\log n\ll\mu\ll n^{1/4}$. Its standard deviation bound is
	smaller than what~\eqref{eq:Stailtransfer} requires by a factor $\mu^{1/2}$.
\end{remark}

\section{Discussion and outlook}\label{sec:discussion}
\subsection{Where the work lies}
\namedthmref{A} holds throughout the regime $\mu\gg\log n$. Most ingredients of
the proof do not depend on the size of $\mu$. The resolvent
identity~\eqref{eq:tmeetsymident} is exact. The degree functional of
Lemma~\ref{lem:degreechannels} and the proxy of Lemma~\ref{lem:proxyconcentration} are
explicit functionals of the graph. \namedthmref{B} concerns $\IPR$ alone.

The one term that is not explicit is the resolvent tail $\Stail$. A bound on its size
gives the central limit theorem only for $\mu\gg n^{1/4}$
(Remark~\ref{rem:whyquarter}). Theorem~\ref{thm:tailconcentration} bounds its
fluctuation instead, through the influence of one edge
(Proposition~\ref{prop:tailinfluence}) and the Efron--Stein inequality.

No delocalisation estimate is used (Remarks~\ref{rem:nodeloc}
and~\ref{rem:tailmechanism}). The vector $u$ is treated as an explicit degree
functional, not through an eigenbasis. The hypothesis $\mu\gg\log n$ enters only
through Lemma~\ref{lem:goodevent}, which places the graph on the good event $\cC_n$.
The operator norm estimates hold on $\cC_n$ for every $\mu\to\infty$.

\subsection{Outlook}
\paragraph{Beyond the expectation.}
\namedthmref{A} is a statement about $t^\pi_{\mathrm{meet}}$, a functional of
the graph obtained by averaging over the two walks. The fluctuation it describes is
therefore the fluctuation of the environment. The walks enter only through the
resolvent identity~\eqref{eq:tmeetsymident}. The law of $\tau_{\mathrm{meet}}$ itself
is a different question. On the directed configuration model it is exponential by the
work of Avena, Capannoli, Hazra and Quattropani~\cite{avena_meeting_2023}. On $G(n,p_n)$
with $np_n\geq(\log n)^{1+\delta}$ and $p_n$ small, the Kolmogorov distance between the
law of $\tau_{\mathrm{meet}}/t^\pi_{\mathrm{meet}}$ given the graph and
$\operatorname{Exp}(1)$ tends to zero in probability~\cite{vanbelle2024meeting}. The two results describe distinct sources and scales of randomness. The
graph-level fluctuation of \namedthmref{A} is of order $\sigma_n$, and
$\sigma_n/n\to0$. It therefore does not affect the exponential law of
$\tau_{\mathrm{meet}}/n$ under the annealed measure.

\paragraph{Other models.}
Section~\ref{sec:resolvent} holds for a general chain for which two independent copies
meet almost surely (Remark~\ref{rem:nonreversible}); no reversibility is needed. The
model enters through
Lemma~\ref{lem:degreemoments}, Lemma~\ref{lem:goodevent} and the estimates of
Section~\ref{sec:transfer}. We do not treat other models here.

\section*{Acknowledgements}
This work was partly funded by the Deutsche Forschungsgemeinschaft (DFG, German
Research Foundation), Project-ID 443891315, within SPP 2265. We gratefully
acknowledge the high-performance computing resources provided by the
Julius-Maximilians-Universit\"at W\"urzburg (JMU), funded by the DFG as a major
research instrumentation grant (\emph{Forschungsgro\ss ger\"at nach Art.~91b GG})
under INST 93/1145-1 FUGG.

\paragraph{Use of AI tools.} The main ideas, results, and original draft of this
paper were developed before generative AI tools became widely available. During
the final stage of manuscript preparation, the authors used large language
models to assist with language editing, computational checks, literature
searches, and internal critical review. The authors independently verified the
mathematical arguments, computations, references, and conclusions and take full
responsibility for the accuracy and content of the manuscript.

\appendix
\section{Deferred proofs}\label{sec:appendixproofs}
In this appendix we give the proofs that were deferred from the main text, and the
computation of the constant in the bias of the remainder.

\subsection{Degrees and the good event}

\begin{proof}[Proof of Lemma~\ref{lem:degreemoments}]
	$S_1$ is twice a $\mathrm{Bin}\big(\binom n2,p\big)$ variable, which gives the first
	line. Each of the $n\binom{n-1}{2}$ potential $2$-stars is present with probability
	$p^2$, which gives $\E(T)$. For the second moments, let $X,Y,Z$ be independent
	$\Ber(p)$ variables and record
	\begin{equation}
		\Cov(XY,XY) = p^2\left(1-p^2\right),
		\qquad
		\Cov(XY,XZ) = p^3(1-p),
		\qquad
		\Cov(X,XY) = p^2(1-p).
	\end{equation}
	Two distinct $2$-stars have nonzero covariance exactly when they share an edge, and
	the number of ordered pairs of distinct $2$-stars sharing an edge is
	$\binom n2\cdot2(n-2)\big(2(n-2)-1\big)=n(n-1)(n-2)(2n-5)$: choose the shared edge,
	then a third vertex and an endpoint for each of the two stars, excluding the case
	where both choices agree. Adding the $n\binom{n-1}{2}$ diagonal terms gives
	$\Var(T)$. For $\Cov(S_1,T)$, each of the $n\binom{n-1}{2}$ $2$-stars has covariance
	$p^2(1-p)$ with each of its two edges, and $S_1$ counts each edge twice, giving
	$4n\binom{n-1}{2}p^2(1-p)$.
\end{proof}

\begin{proof}[Proof of Lemma~\ref{lem:goodevent}]
	\emph{The degree event.} $d_x$ is $\mathrm{Bin}(n-1,p_n)$ with mean $\mu-p_n$. For
	$n$ large, $p_n\leq1\leq\frac\nu2\mu$, hence
	$\{|d_x-\mu|>\nu\mu\}\subseteq\{|d_x-\E d_x|>\frac\nu2\mu\}$. The multiplicative
	Chernoff bound, applied with deviation $\frac\nu2\mu\geq\frac\nu2\E d_x$, gives
	$\P\left(\left|d_x/\mu-1\right|>\nu\right)\leq2\exp(-c_\nu\mu)$ with $c_\nu>0$
	depending only on $\nu$, and a union bound over $x\in V$ together with $\mu\gg\log n$ makes $\P(\cF_\nu^c)$
	smaller than any fixed power of $n$.

	\emph{The spectral event.} Let $d$ denote the degree vector. Since
	$\sqrt\pi_x=\sqrt{d_x/\vol(G)}$ we have
	$\sqrt\pi\sqrt\pi^{\,t}=D^{-1/2}\left(dd^t/\vol(G)\right)D^{-1/2}$, and since $\hat P$
	is symmetric with $\hat P\sqrt\pi=\sqrt\pi$,
	\begin{equation}\label{eq:lamstaridentity}
		\lambda_\star\left(\hat P\right)
		= \left\Vert\hat P - \sqrt\pi\sqrt\pi^{\,t}\right\Vert
		= \left\Vert D^{-1/2}\left(A-\frac{dd^t}{\vol(G)}\right)D^{-1/2}\right\Vert
		\leq \frac{1}{d_{\min}}\left\Vert A - \frac{dd^t}{\vol(G)}\right\Vert .
	\end{equation}
	On $\cF_\nu$ the prefactor is at most $\left((1-\nu)\mu\right)^{-1}$, so it suffices
	that the adjacency matrix, centred at the \emph{empirical} rank-one degree profile
	rather than at $\E(A)$, satisfy
	\begin{equation}\label{eq:centredadjacency}
		\left\Vert A - \frac{dd^t}{\vol(G)}\right\Vert = O\left(\sqrt\mu\right)
		\qquad\text{with probability } 1-O\left(n^{-k}\right).
	\end{equation}
	We derive~\eqref{eq:centredadjacency} from a bound on $X\defeq A-\E(A)$.

	\emph{The norm of $X$.} The matrix $X$ is symmetric with zero diagonal, and its
	entries $X_{xy}$ with $x<y$ are independent, centred and bounded by $1$, and every row has variance sum
	$\max_x\sum_y\E(X_{xy}^2)\leq\mu$. By~\cite[Corollary~3.12 and
	Remark~3.13]{bandeira2016sharp}, applied with $\varepsilon=1/2$, there is an
	absolute constant $c$ such that
	$\P(\Vert X\Vert\geq3\sqrt2\sqrt\mu+t)\leq ne^{-t^2/c}$ for every $t\geq0$. Here we
	have used $\max_{x,y}\Vert X_{xy}\Vert_\infty\leq1$.
	Taking $t=\sqrt{c(k+1)\log n}$ and using $\mu\gg\log n$,
	\begin{equation}\label{eq:AminusEA}
		\Vert X\Vert \leq C_4\sqrt\mu
		\qquad\text{with probability } 1-O\left(n^{-k}\right).
	\end{equation}

	\emph{From $\E(A)$ to the empirical profile.} Put $\bar d\defeq\vol(G)/n$ and
	$e\defeq d-\bar d\,\mathbf1$, so that $\sum_xe_x=0$. Since
	$d-(n-1)p\,\mathbf1=X\mathbf1$, we have $\Vert d-(n-1)p\,\mathbf1\Vert\leq\sqrt n\Vert X\Vert$.
	The vector $e$ is the projection of $d-(n-1)p\,\mathbf1$ onto the vectors with sum
	zero, so $\Vert e\Vert\leq\sqrt n\Vert X\Vert$, and
	$|\bar d-(n-1)p|\leq\Vert X\Vert$. With $J$ the all-ones matrix and $\vol(G)=n\bar d$,
	\begin{equation*}
		\frac{dd^t}{\vol(G)} = \frac{\bar d}{n}\,J
		+ \frac{\mathbf1e^t+e\mathbf1^t}{n} + \frac{ee^t}{n\bar d}.
	\end{equation*}
	Since $\E(A)=p(J-I)$ and $\Vert J\Vert=n$,
	\begin{equation*}
		\left\Vert A-\frac{dd^t}{\vol(G)}\right\Vert
		\leq \Vert X\Vert + p + \left|np-\bar d\right|
		+ \frac{2\Vert e\Vert}{\sqrt n} + \frac{\Vert e\Vert^2}{n\bar d}
		\leq 4\Vert X\Vert + 2 + \frac{\Vert X\Vert^2}{\bar d}.
	\end{equation*}
	On $\cF_\nu$ we have $\bar d\geq(1-\nu)\mu$, so on $\cF_\nu$ and the event
	of~\eqref{eq:AminusEA} the right side is $O(\sqrt\mu)$. This
	proves~\eqref{eq:centredadjacency} and gives $\cG_\nu$ with a suitable
	$C_\star=C_\star(\nu,k)$. The same estimate is the concentration of the normalised
	Laplacian above the connectivity threshold~\cite{cojaoghlan2007laplacian,
	lelevinavershynin2017}, which rests on the bound of Feige and
	Ofek~\cite{feige2005spectral}.

	The scales~\eqref{eq:goodeventscales} are immediate from $d_x\asymp\mu$ and
	$\pi_x\asymp n^{-1}$.
\end{proof}

\subsection{The proxy}

\begin{proof}[Proof of Lemma~\ref{lem:Kuexact}]
	For~\eqref{eq:Bdiag}, note that
	\begin{equation*}
		\hat P\Pi\hat P=D^{-1/2}AD^{-1/2}\cdot\vol(G)^{-1}D\cdot D^{-1/2}AD^{-1/2}
		=\vol(G)^{-1}D^{-1/2}A^2D^{-1/2},
	\end{equation*}
	and
	$(C_A)_{xx}=d_x$. The cancellation of $d_x$ is what makes the diagonal
	constant; it is the reason the term $n/\vol(G)^2$ disappears
	from~\eqref{eq:Kunormexact}.

	For~\eqref{eq:wclosed}, $\hat P\sqrt\pi=\sqrt\pi$ gives
	$(\hat P\otimes\hat P)\phi=\phi$, and $u=\phi-(I-E)\phi$ with $(I-E)\phi$
	corresponding to the matrix $\Pi$, so
	\begin{equation}
		\left(\hat P\otimes\hat P\right)u
		\ \longleftrightarrow\ \sqrt\pi\sqrt\pi^{\,t} - \hat P\Pi\hat P
		= \sqrt\pi\sqrt\pi^{\,t} - B.
	\end{equation}
	Applying $E$, that is zeroing the diagonal, gives $U-B^\circ$
	using~\eqref{eq:Bdiag}. Finally $Eu=u$ and $\Vert u\Vert^2=1-c$ give
	\begin{equation}
		w = Ku = E\left(\hat P\otimes\hat P\right)u - u\Vert u\Vert^2
		\ \longleftrightarrow\ U - B^\circ - (1-c)U = c\,U - B^\circ.
	\end{equation}

	For~\eqref{eq:uwexact} and~\eqref{eq:Kunormexact} we need two inner products. First
	$\langle U,B^\circ\rangle_F=\langle\sqrt\pi\sqrt\pi^{\,t},B\rangle_F
	-\sum_x\pi_x B_{xx}=\sqrt\pi^{\,t}B\sqrt\pi-\vol(G)^{-1}$, and
	$\sqrt\pi^{\,t}B\sqrt\pi=\sqrt\pi^{\,t}\hat P\Pi\hat P\sqrt\pi
	=\sqrt\pi^{\,t}\Pi\sqrt\pi=\sum_x\pi_x^2=c$, so
	\begin{equation*}
		\left\langle U,B^\circ\right\rangle_F = c - \frac{1}{\vol(G)}.
	\end{equation*}
	Hence
	$\langle u,w\rangle=c\Vert U\Vert_F^2-\langle U,B^\circ\rangle_F
	=c(1-c)-c+\vol(G)^{-1}=\vol(G)^{-1}-c^2$, which is~\eqref{eq:uwexact}. Second,
	$\Vert B^\circ\Vert_F^2=\sum_{x\neq y}B_{xy}^2=\Psi/\vol(G)^2$ by~\eqref{eq:Bdiag}.
	Therefore
	\begin{equation}
		\Vert w\Vert^2 = c^2(1-c) - 2c\left(c-\frac{1}{\vol(G)}\right)
		+ \frac{\Psi}{\vol(G)^2},
	\end{equation}
	which is~\eqref{eq:Kunormexact}.

	For~\eqref{eq:Kunormsplit}, substitute $\hat P=\sqrt\pi\sqrt\pi^{\,t}+M$
	into $B=\hat P\Pi\hat P$. Since $\sqrt\pi^{\,t}\Pi\sqrt\pi=c$ and
	$\sqrt\pi^{\,t}\Pi=q^{\,t}$,
	\begin{equation*}
		B = c\,\sqrt\pi\sqrt\pi^{\,t} + \sqrt\pi\left(Mq\right)^t
		+ \left(Mq\right)\sqrt\pi^{\,t} + M\Pi M.
	\end{equation*}
	The four summands are pairwise orthogonal in the Frobenius inner product: every
	cross term carries a factor $M\sqrt\pi=0$, and
	$\langle\sqrt\pi(Mq)^t,(Mq)\sqrt\pi^{\,t}\rangle_F=(\sqrt\pi^{\,t}Mq)^2=0$ as well.
	Hence $\Vert B\Vert_F^2=c^2+2\Vert Mq\Vert^2+\Vert M\Pi M\Vert_F^2$, and
	since $\Vert B^\circ\Vert_F^2=\Vert B\Vert_F^2-n/\vol(G)^2$ by~\eqref{eq:Bdiag},
	replacing $\Psi/\vol(G)^2-c^2$ in~\eqref{eq:Kunormexact}
	gives~\eqref{eq:Kunormsplit}.
\end{proof}

\begin{remark}[The constant of the proxy]\label{rem:proxyconstant}
	In~\eqref{eq:Kunormexact} the terms $\Psi/\vol(G)^2$ and $c^2$ are each of order
	$n^{-2}$, while their difference is of order $n^{-1}\mu^{-2}$. An expansion of the
	two terms separately would need relative precision $\mu^2/n$. In~\eqref{eq:Kunormsplit}
	this cancellation is done algebraically, and every remaining term is of the order of
	the answer or smaller.

	The following calculation is heuristic at one identified step and is not used in
	the proofs. On $\cC_n\cap\mathcal V_n$, $\Vert Mq\Vert=\Vert Mq_\perp\Vert\leq
	\lambda_\star\Vert q_\perp\Vert=O(n^{-1}\mu^{-1})$ by~\eqref{eq:qperp}, so the first
	term of~\eqref{eq:Kunormsplit} is $O(n^{-2}\mu^{-2})$ and negligible by a factor
	$n$. The three explicit terms are close to $(-1+2p_n-p_n^2)/(n\mu^2)$ on $\cC_n$.

	The heuristic step is to replace every degree by $\mu$. Then $\Pi=n^{-1}I$, so
	$\Vert M\Pi M\Vert_F^2=n^{-2}\Vert M^2\Vert_F^2=n^{-2}\tr(M^4)$, and $\hat P=A/\mu$
	and $\sqrt\pi\sqrt\pi^{\,t}=n^{-1}J$, so $M=\mu^{-1}(A-p_nJ)=\mu^{-1}(X-p_nI)$, where
	$X\defeq A-\E(A)$ is symmetric with zero diagonal and independent centred
	off-diagonal entries of variance $\sigma^2\defeq p_n(1-p_n)$. Now
	\begin{equation}\label{eq:trW4}
		\E\tr\left(X^4\right)
		= \sum_{x,y,z,t}\E\left(X_{xy}X_{yz}X_{zt}X_{tx}\right),
	\end{equation}
	and a term survives only if every unordered pair occurs an even number of times along
	the closed walk $x\to y\to z\to t\to x$. A walk with four distinct edges is a
	$4$-cycle and contributes $0$; the surviving configurations use two pairs twice each,
	which forces $z=x$ or $t=y$. If exactly one of the two holds, the term is
	$\sigma^4$; this happens for $2n(n-1)(n-2)$ walks (the walks $x\to y\to x\to t\to x$
	with $t\neq y$ and $x\to y\to z\to y\to x$ with $z\neq x$). If both hold, the walk is
	$x\to y\to x\to y\to x$ and the term is $\E(X_{xy}^4)=\sigma^2(1-3\sigma^2)$; this
	happens for $n(n-1)$ walks. Hence, exactly,
	$\E\tr(X^4)=2n(n-1)(n-2)\sigma^4+n(n-1)\sigma^2(1-3\sigma^2)$. Since
	$n\sigma^2=\mu(1-p_n)$ and $\limsup p_n<1$, this is
	$2n^3\sigma^4(1+O(\mu^{-1}))=2n^3p_n^2(1-p_n)^2(1+O(\mu^{-1}))$. The
	shift by $-p_nI$ contributes only lower-order terms: $\tr(X^3)$ requires a triangle traversed once and has
	mean $0$, and $6p_n^2\E\tr(X^2)=6n^2p_n^3(1-p_n)$ is smaller than the main term by a
	factor $3\mu/(n^2(1-p_n))$. With $n^3p_n^2=n\mu^2$, the heuristic step gives
	\begin{equation}\label{eq:trM4}
		\E\tr\left(M^4\right) \approx \frac{2n\left(1-p_n\right)^2}{\mu^2},
	\end{equation}
	and therefore, since $2(1-p_n)^2-1+2p_n-p_n^2=(1-p_n)^2$,
	\begin{equation}\label{eq:proxyconstant}
		\E\left(\Vert Ku\Vert^2\right)
		\approx \frac{\left(1-p_n\right)^2}{n\mu^2}.
	\end{equation}
	The step discards the degree normalisation, whose effect on $\tr(M^4)$ is of
	relative order $\mu^{-1/2}$ termwise. The factor $(1-p_n)^2$ is the one that
	appears in $\sigma_n$.
\end{remark}

\subsection{The influence of one edge}

\begin{proof}[Proof of Lemma~\ref{lem:winfluence}]
	Write $\Lambda\defeq D^{-1/2}$ and $\Lambda'=\Lambda+Z$ with $Z\defeq\diag(\zeta)$,
	$\zeta$ supported on $\{a,b\}$. On $\cC_n\cap\cC_n^{(e)}$ all degrees of both graphs
	lie in $[(1-\nu)\mu,(1+\nu)\mu]$, so
	\begin{equation}\label{eq:etazeta}
		\left|\eta_x\right| \defeq \left|\sqrt{d'_x}-\sqrt{d_x}\right| \leq \frac{C}{\sqrt\mu},
		\qquad
		\left|\zeta_x\right| \leq \frac{C}{\mu^{3/2}},
		\qquad x\in\{a,b\},
	\end{equation}
	both vanishing off $\{a,b\}$, and $\vol(G),\vol(G^{(e)})\asymp n\mu$.

	\emph{The perturbation of $\hat P$.} Since $\hat P=\Lambda A\Lambda$,
	\begin{equation}\label{eq:Xisplit}
		\Xi = \Lambda'\left(\Delta A\right)\Lambda' + ZA\Lambda' + \Lambda AZ,
	\end{equation}
	whose three summands have ranks at most $2$, $2$ and $2$, giving the rank bound
	in~\eqref{eq:Xidecomp}. For the norms,
	$\Vert\Lambda'(\Delta A)\Lambda'\Vert_F=\sqrt2/\sqrt{d'_ad'_b}\leq C\mu^{-1}$
	by~\eqref{eq:toggle}, while $ZA\Lambda'$ is supported on the rows $\{a,b\}$ and
	\begin{equation}
		\left\Vert\left(A\Lambda'\right)_{x,\cdot}\right\Vert^2
		= \sum_{y}\frac{A_{xy}^2}{d'_y} \leq \frac{d_x}{d'_{\min}} \leq C,
	\end{equation}
	so $\Vert ZA\Lambda'\Vert_F\leq C\mu^{-3/2}$, and likewise for $\Lambda AZ$. This
	gives~\eqref{eq:Xidecomp}.

	\emph{The perturbation of $\widehat W$.} That $W=\widehat W-\diag(\widehat W)$ is the
	identity $\widehat W-W=c\,\Pi-\vol(G)^{-1}I$, read off from~\eqref{eq:wclosed}. With
	$g\defeq c/\vol(G)$ and $\Gamma\defeq\Lambda A^2\Lambda$ we have, since
	$\sqrt\pi=\Lambda^{-1}\mathbf1/\sqrt{\vol(G)}$ and $B=\vol(G)^{-1}\Gamma$
	by~\eqref{eq:Bdiag},
	\begin{equation}\label{eq:Whatexplicit}
		\widehat W = g\,\sqrt d\,\sqrt d^{\,t} - \frac{1}{\vol(G)}\,\Gamma,
		\qquad \sqrt d\defeq\left(\sqrt{d_x}\right)_{x\in V}.
	\end{equation}
	Differentiating each factor and using
	$\Delta(\vol(G)^{-1})\Gamma=\theta_e\vol(G)^{-1}\Gamma
	=\theta_e(g\sqrt d\sqrt d^{\,t}-\widehat W)$ with
	$\theta_e\defeq\vol(G)\Delta(\vol(G)^{-1})=-2\epsilon/\vol(G^{(e)})$,
	\begin{equation}\label{eq:DeltaWhat}
		\Delta\widehat W
		= \underbrace{\left(\Delta g\right)\sqrt{d'}\sqrt{d'}^{\,t}
		+ g\left(\eta\sqrt{d'}^{\,t}+\sqrt d\,\eta^t\right)
		- \theta_e\,g\,\sqrt d\sqrt d^{\,t}
		- \frac{1}{\vol(G^{(e)})}\Delta\Gamma}_{\eqdef X_e}
		\ +\ \theta_e\widehat W .
	\end{equation}
	Here $|\theta_e|\leq2/\vol(G^{(e)})\leq C(n\mu)^{-1}$, as claimed. The first three
	summands of $X_e$ have ranks at most $1$, $2$ and $1$. For the fourth, writing
	$C_A\defeq A^2$ and $\Delta C_A=AA'-A^2+(A'-A)A'=A\Delta A+\Delta A\,A'$, each of
	whose two terms has rank at most $2$ by~\eqref{eq:toggle},
	\begin{equation}\label{eq:DeltaGamma}
		\Delta\Gamma = \Lambda'\left(\Delta C_A\right)\Lambda' + ZC_A\Lambda' + \Lambda C_AZ
	\end{equation}
	has rank at most $4+2+2=8$. Altogether $\operatorname{rank}X_e\leq1+2+1+8=12$.

	\emph{Sizes.} Write $S_1=\vol(G)$ and $S_2=\sum_xd_x^2$, so $g=S_2/S_1^3$. Toggling
	changes $S_1$ by $2\epsilon$ and $S_2$ by $2\epsilon(d_a+d_b)+2$, so on
	$\cC_n\cap\cC_n^{(e)}$, where $S_1\asymp n\mu$ and $S_2\asymp n\mu^2$,
	\begin{equation}
		\left|\Delta g\right|
		\leq \frac{\left|\Delta S_2\right|}{S_1'^{\,3}}
		+ S_2\left|\frac{1}{S_1'^{\,3}}-\frac{1}{S_1^3}\right|
		\leq \frac{C\mu}{(n\mu)^3} + \frac{Cn\mu^2}{(n\mu)^4}
		\leq \frac{C}{n^3\mu^2},
	\end{equation}
	and $g\leq C(n^2\mu)^{-1}$. Since
	$\Vert\sqrt{d'}\sqrt{d'}^{\,t}\Vert_F=\Vert\sqrt{d'}\Vert^2=\vol(G^{(e)})\leq Cn\mu$
	and $\Vert\eta\sqrt{d'}^{\,t}\Vert_F=\Vert\eta\Vert\Vert\sqrt{d'}\Vert
	\leq C\mu^{-1/2}\sqrt{n\mu}=C\sqrt n$ by~\eqref{eq:etazeta}, the first three summands
	of $X_e$ have Frobenius norms at most
	\begin{equation}
		\frac{C}{n^3\mu^2}\cdot n\mu = \frac{C}{n^2\mu},
		\qquad
		\frac{C}{n^2\mu}\cdot\sqrt n = \frac{C}{n^{3/2}\mu},
		\qquad
		\frac{C}{n\mu}\cdot\frac{C}{n^2\mu}\cdot n\mu = \frac{C}{n^2\mu}
	\end{equation}
	respectively, all at most $Cn^{-1}\mu^{-3/2}$ because $\mu\leq n$. For the fourth,
	$\Vert Ae_x\Vert^2=d_x\leq C\mu$ gives
	$\Vert A\Delta A\Vert_F=\sqrt{d_a+d_b}\leq C\sqrt\mu$ and similarly
	$\Vert\Delta A\,A'\Vert_F\leq C\sqrt\mu$, so
	$\Vert\Lambda'(\Delta C_A)\Lambda'\Vert_F\leq\Vert\Delta C_A\Vert_F/d'_{\min}
	\leq C\mu^{-1/2}$. For the remaining two terms of~\eqref{eq:DeltaGamma},
	$A=D^{1/2}\hat PD^{1/2}$ and $\Vert\hat P\Vert_{\mathrm{op}}=1$ give
	$\Vert A\Vert_{\mathrm{op}}\leq d_{\max}\leq C\mu$, whence
	\begin{equation}
		\left\Vert\left(C_A\Lambda'\right)_{x,\cdot}\right\Vert^2
		= \sum_y\frac{\left(A^2\right)_{xy}^2}{d'_y}
		\leq \frac{\Vert A\Vert_{\mathrm{op}}^2\Vert Ae_x\Vert^2}{d'_{\min}}
		\leq C\mu^2,
		\qquad x\in\{a,b\},
	\end{equation}
	so $\Vert ZC_A\Lambda'\Vert_F\leq C\mu^{-3/2}\cdot\mu=C\mu^{-1/2}$
	by~\eqref{eq:etazeta}, and likewise for $\Lambda C_AZ$. Hence
	$\Vert\Delta\Gamma\Vert_F\leq C\mu^{-1/2}$ and the fourth summand of $X_e$ has
	Frobenius norm at most $C\mu^{-1/2}/(n\mu)=Cn^{-1}\mu^{-3/2}$, which
	proves~\eqref{eq:Wsplit}.

	\emph{The two consequences.} Since $\Vert\diag(X)\Vert_F\leq\Vert X\Vert_F$ and
	$\Vert\widehat W\Vert_F\leq\Vert W\Vert_F+\Vert c\Pi-\vol(G)^{-1}I\Vert_F
	\leq C(\sqrt n\mu)^{-1}$ by Lemma~\ref{lem:deltabound} and~\eqref{eq:goodeventscales},
	\begin{equation}
		\Vert\Delta w\Vert = \Vert\Delta W\Vert_F \leq 2\Vert\Delta\widehat W\Vert_F
		\leq 2\Vert X_e\Vert_F + 2\left|\theta_e\right|\Vert\widehat W\Vert_F
		\leq \frac{C}{n\mu^{3/2}} + \frac{C}{n\mu}\cdot\frac{C}{\sqrt n\,\mu}
		\leq \frac{C}{n\mu^{3/2}}.
	\end{equation}
	Finally $U=\vol(G)^{-1}(\sqrt d\sqrt d^{\,t}-D)$, so
	\begin{equation}
		\Delta U = \Delta\left(\frac{1}{\vol(G)}\right)\left(\sqrt d\sqrt d^{\,t}-D\right)
		+ \frac{1}{\vol(G^{(e)})}\left(\eta\sqrt{d'}^{\,t}+\sqrt d\,\eta^t-\Delta D\right),
	\end{equation}
	whose two terms have Frobenius norms at most $C(n\mu)^{-2}\cdot Cn\mu=C(n\mu)^{-1}$
	and $C(n\mu)^{-1}(C\sqrt n+\sqrt2)\leq C(\sqrt n\mu)^{-1}$.
\end{proof}

\printbibliography

\end{document}